\documentclass[10pt]{amsart}

\usepackage{amssymb,amsmath,amsfonts,amsthm}
\usepackage{graphicx}
\usepackage{subcaption}
\usepackage{mathtools}
\renewcommand{\thesubfigure}{\alph{subfigure}}

\usepackage{booktabs}
\usepackage{color}
\usepackage{algorithm,algorithmic}
\usepackage{multirow}
\usepackage{url}
\usepackage{float}
\usepackage{bm}
\usepackage{makecell}
\usepackage{xr}
\usepackage{mathrsfs,amsbsy}
\usepackage{dsfont}
\usepackage{enumerate}
\usepackage{eucal}
\usepackage{stmaryrd}
\usepackage{tikz}
\usetikzlibrary{arrows.meta,calc}

\newtheorem{theorem}{Theorem}[section]
\newtheorem{lemma}[theorem]{Lemma}
\newtheorem{corollary}[theorem]{Corollary}
\newtheorem{assumption}[theorem]{Assumption}
\newtheorem{remark}[theorem]{Remark}

\newtheorem{proposition}[theorem]{Proposition}

\date{Sept 24, 2026 version}
\begin{document}

\title[Residual-Compatible Framework for IFE Methods]
      {A Residual-Compatible Framework for Immersed Finite Element Methods for Interface Problems}

\author{ So-Hsiang Chou}			
\thanks{
 Department of Mathematics and Statistics, Bowling Green
State University, Bowling Green, OH, 43403-0221.
{{\tt email: chou@bgsu.edu.}}
}
\begin{abstract}
Classical immersed finite element methods are typically constructed by enforcing transmission conditions on local piecewise polynomial spaces. For interface problems whose transmission laws couple multiple interface quantities, this construction becomes increasingly restrictive, motivating a different construction principle. In this paper, we propose a residual-compatible framework for constructing immersed finite element methods directly from the underlying variational formulation. The weak formulation naturally identifies an interface residual that characterizes the interface coupling. This residual becomes the organizing principle for constructing the local approximation space and its associated degrees of freedom.

As a first realization of the proposed framework, we develop an
immersed finite element for elliptic interface problems with coupled
solution and flux jumps. The interpolation theory is built upon the
stability of the local interpolation matrix, avoiding geometric
transformations between reference and physical interface elements.
Combined with a stabilized Galerkin formulation compatible with the
interface residual, the proposed method achieves first-order convergence in the mesh-dependent energy norm, while the numerical experiments exhibit second-order convergence in the $L^2$-norm.

The proposed framework shifts the construction of immersed finite element methods from enforcing interface conditions to representing the interface quantities revealed by the underlying variational formulation.

\end{abstract}
\maketitle
\begin{center}
\small
Accepted for publication in the
\textit{Journal of Computational and Applied Mathematics}.
\end{center}
\section{Introduction}

Many physical processes involve two or more media separated by an
internal interface across which different transmission laws are
imposed. Typical examples include composite materials, biological
membranes, imperfect thermal contact, thin coatings, and elastic
bodies connected through spring-type interfaces. The governing
equations are usually elliptic partial differential equations with
piecewise smooth coefficients, while the interaction between adjacent
media is described by transmission conditions prescribed on the
interface. Depending on the underlying physical model, these
conditions may prescribe the jumps in the solution and its normal flux
explicitly, or they may relate them through more general interface
laws. The accurate numerical treatment of such interface problems has
received considerable attention because of their broad scientific and
engineering applications.

When the interface geometry is complicated or evolves with time,
constructing body-fitted meshes may become computationally expensive.
Unfitted numerical methods avoid repeated mesh generation by allowing
the interface to cut through a fixed background mesh while retaining
the flexibility of standard discretizations. Among these approaches,
immersed finite element (IFE) methods have developed into an effective
framework for solving elliptic interface problems on unfitted meshes.
Over the past two decades, conforming and nonconforming immersed
finite element methods, partially penalized formulations, enriched
immersed finite element methods, immersed finite volume methods, and
higher-order constructions have been developed for a broad class of
interface problems
\cite{
LiLin2003,
HeLinLin2009,
HeLinLinZhang2013,
LinLinZhang2015,
ChouKwakWee,
kwakWeeChang,
guo2018nonconforming,
GuoMoving,
adjerid2020enriched2}.
These developments demonstrate that immersed finite element methods
can achieve high-order accuracy while preserving the simplicity of
background meshes independent of the interface geometry. Three-dimensional immersed finite element constructions and their
a priori analysis have also been developed; see, for example,
\cite{GuoLin2020,GuoZhang2021}.

Despite their diversity, most existing immersed finite element methods
share a common construction philosophy. One first specifies local
approximation spaces on the two sides of the interface and then
determines the unknown coefficients by enforcing the interface
transmission conditions together with suitable interpolation
conditions. This strategy has proved highly successful for classical
transmission problems, where the jumps in the solution and the normal
flux are prescribed explicitly. As interface models become more
general, however, the transmission conditions often involve coupled
interface quantities rather than prescribed jumps alone. In such
situations, incorporating the interface conditions directly into the
local approximation space becomes increasingly complicated and suggests
the need for a different organizing principle for constructing local immersed finite element spaces.

The present work is motivated by imperfect interface models in which
the jump of the solution is coupled to the normal flux through a Robin-type transmission law. Such interface conditions arise naturally in
models of imperfect thermal contact, biological membranes, and highly
conducting thin layers. Instead of prescribing the jump explicitly,
the interface law relates the jump and the normal derivative through
\[
[u]-\kappa\partial_nu^+=g_1,
\]
together with the flux jump condition
\[
[\beta\partial_nu]=g_2.
\]
These coupled interface conditions suggest that the interface law
itself, rather than the individual jump quantities, should be regarded
as the primary object in the numerical approximation.

Imperfect-interface and Robin-type transmission problems have also been
treated by several related finite element approaches. Earlier work includes
iterative finite element treatments of imperfect contact and enriched or
unfitted formulations for weakly bonded interfaces and thermal contact
resistance \cite{Weisz1996,YvonnetEtAl2011}. More closely related to the
present model, finite element formulations have been developed for
Robin-type jumps and for implicit jump conditions
\cite{KwakLeeHyon2017,JoKwak2018}. These methods provide important
treatments of coupled interface laws. The present approach differs in using
the interface residual identified by the weak formulation itself to organize
the local degrees of freedom and the reconstruction on unfitted interface
elements.

The central idea of the present paper is to derive the local immersed
finite element directly from the continuous weak formulation. The weak
formulation identifies the interface residual
\(
R_\Gamma(u)
=
[u]-\kappa\partial_nu^+
\)
as the quantity appearing naturally in the interface contribution.
Guided by this observation, we construct a residual-compatible
immersed finite element whose local degrees of freedom are designed to
represent the interface quantities entering the weak formulation.
The term \emph{residual-compatible} reflects the fact that the local
degrees of freedom are constructed to be compatible with the interface
residual itself, rather than with the jump and normal derivative
separately. In particular, the interface residual is incorporated
directly into the local degrees of freedom rather than being enforced
implicitly through the local polynomial coefficients.

This residual-compatible viewpoint should be distinguished from both local
enrichment and the stabilization mechanisms used in the global formulation.
Enrichment concerns the choice of the local polynomial space, while
interior-penalty stabilization controls the nonconforming coupling between
neighboring elements and the interface stabilization term controls the
residual mismatch on the discrete interface. These mechanisms are used in
the present method, but none constitutes the residual-compatible principle
itself. The latter concerns how the interface law identified by the weak
formulation is represented in the local degrees of freedom and used to
organize the local reconstruction.

This viewpoint also leads to a different analytical framework.
Instead of relying primarily on geometric transformations between
reference and physical interface elements, the analysis centers on the
local interpolation matrix associated with the residual-compatible
degrees of freedom.  Unisolvency, uniform stability of the local
interpolation matrix, boundedness of the local interpolation operator,
and the resulting approximation estimates are established within a
unified framework.  This organization separates the geometric
properties of interface elements from the algebraic properties of the
interpolation system and provides a framework in which higher-order constructions may be investigated.

More generally, the same construction principle may be applied whenever
the weak formulation identifies an interface residual
\(
 R_\Gamma(u)=g
\)
associated with the transmission law.  In that case the quantities
entering $ R_\Gamma$ provide natural candidates for the local
degrees of freedom.  The resulting local approximation space and its
unisolvency, however, depend on the particular interface law.  The
Robin-type condition considered here provides the first concrete
realization of this general principle.

The principal contributions of this paper are summarized as follows.
\begin{enumerate}
\item
We introduce a residual-compatible construction principle for immersed
finite element methods. Starting from the continuous weak formulation,
the local degrees of freedom are derived from the interface quantities
appearing naturally in the variational formulation rather than being
constructed solely from the interface jump conditions.

\item
We construct a lowest-order residual-compatible immersed finite element
for imperfect interface problems and establish its unisolvency together
with a stable interpolation framework based on the associated local
interpolation matrix.

\item
We develop a stabilized immersed finite element formulation that is
naturally compatible with the residual-based degrees of freedom and
establish the corresponding interpolation error estimates and
convergence theory.

\item
Numerical experiments are presented to verify the theoretical analysis
and to demonstrate the effectiveness of the proposed method for interface
problems with both continuous and discontinuous traces.
\end{enumerate}

Although the present paper develops only a lowest-order construction, the
residual-compatible viewpoint itself is not tied to a particular polynomial
degree. The present construction provides a framework for investigating
higher-order immersed finite elements whose local degrees of freedom are
derived directly from the interface quantities appearing in the underlying
weak formulation.

\section{Continuous Problem and Broken Identities}

In this section we derive the continuous identities that form the basis of
our discontinuous Galerkin formulation. Rather than introducing the weak
formulation directly, we first establish an elementwise Green identity on
broken function spaces. The discrete bilinear form in Section~4 will then
follow naturally from this identity.


\subsection{Strong Interface Problem}

Let $\Omega\subset\mathbb{R}^2$ be a bounded polygonal domain, and let
$\Gamma\subset\Omega$ be a closed smooth interface that separates
$\Omega$ into two disjoint open subdomains $\Omega^-$ and $\Omega^+$,
so that
\(
\Omega\setminus\Gamma
=
\Omega^-\mathbin{\dot\cup}\Omega^+.
\)
Throughout the paper, the unit normal vector $n$ is taken to point from
$\Omega^-$ toward $\Omega^+$.

We consider the imperfect interface problem
\begin{align}
-\nabla\cdot(\beta^\pm\nabla u^\pm)
&=
f^\pm
&&\text{in }\Omega^\pm,
\\
u&=0
&&\text{on }\partial\Omega,
\\
u^+-u^-
-\kappa\partial_nu^+
&=
g_1
&&\text{on }\Gamma,
\\
\beta^+\partial_nu^+
-
\beta^-\partial_nu^-
&=
g_2
&&\text{on }\Gamma.
\end{align}

Throughout the paper we assume
\(
\beta^\pm>0,
\qquad
\kappa>0.
\)

For convenience, the physical jumps across the interface are denoted by
\[
[u]
:=
u^+-u^-,
\]
and
\[
[\beta\partial_nu]
:=
\beta^+\partial_nu^+
-
\beta^-\partial_nu^-.
\]

\begin{assumption}[Mesh and Interface Regularity]
\label{ass:regularity}

Throughout this paper we assume that

\begin{enumerate}
\item the triangulation $\mathcal T_h$ is shape regular;
\item the interface $\Gamma$ is of class $C^2$;
\item for sufficiently small $h$, the interface intersects every
interface element in exactly two distinct edge points and intersects
each edge at most once;
\item the two polygonal subregions generated in every interface
element are uniformly shape regular, and the normalized distances
from the vertices of the quadrilateral subregion to the interface
segment are bounded below uniformly; equivalently, with the notation
of Section~3,
\[
   |\widehat r_B|,\ |\widehat r_C| \ge c_0>0,
\]
\item for every interface element $K$, each interface cut divides $K$
into two subregions whose areas are bounded below by a fixed positive
fraction of the area of $K$. More precisely, there exists a constant
$\theta_0>0$, independent of $h$, such that each subregion has area
at least $\theta_0|K|$.
\end{enumerate}
\end{assumption}

\begin{remark}
The lower-bound condition in Assumption~\ref{ass:regularity}(5)
excludes arbitrarily small interface cuts.  It is imposed here to obtain
uniform local reconstruction and trace estimates with constants
independent of the interface position.  In particular, it prevents the
normalized triangular subregion and the interface segment from
degenerating.  The treatment of arbitrarily small cuts would require a
separate stability analysis and is not considered in the present work.
\end{remark}

\subsection{Residual-Compatible Broken Identity}

For a function $v$ that is smooth on each side of the interface, define the
interface residual
\begin{equation}
R_\Gamma(v)
:=
[v]-\kappa\partial_{ n}v^+.
\label{eq:interface_residual}
\end{equation}
The first interface condition becomes
\begin{equation}
R_\Gamma(u)=g_1
\qquad\text{on }\Gamma.
\label{eq:residual_interface_condition}
\end{equation}

Let $\mathcal T_h$ be a shape-regular triangulation of $\Omega$. For every element \(K\in\mathcal T_h\), define
\begin{equation}\label{eq:KpKm}
K^\pm=K\cap\Omega^\pm,
\qquad
\Gamma_K=K\cap\Gamma.
\end{equation}
For a non-interface element, one of \(K^\pm\) is empty and
\(\Gamma_K=\varnothing\).
Let $\mathcal E_h^{\circ}$ denote the set of interior mesh edges.
For each
\[
e=K_1\cap K_2\in\mathcal E_h^{\circ},
\]
choose a unit normal $\mathbf n_e$ pointing from $K_1$ to $K_2$.  For a piecewise smooth function $v$, define the jump across $e$ by
\begin{equation}\label{eq:v_jump}
\llbracket v\rrbracket_e
=
v|_{K_1}-v|_{K_2}.
\end{equation}

Let $\mathbf n_\Omega$ denote the outward unit normal to
$\partial\Omega$, and define
\[
B_{\partial\Omega}(u,v)
:=
\int_{\partial\Omega}
\beta\,\partial_{\mathbf n_\Omega}u\,v\,ds.
\]

\begin{proposition}[Residual-compatible broken identity]
Suppose $u$ is a sufficiently smooth solution of the interface problem.
Then, for every piecewise smooth test function $v$,
\begin{align}
&\sum_{K\in\mathcal T_h}
\sum_{\sigma=\pm}
\int_{K^\sigma}
\beta^\sigma
\nabla u^\sigma\cdot\nabla v^\sigma\,dx
+
\int_\Gamma
\frac{\beta^+}{\kappa}
[u][v]\,ds
\notag\\
&=
\sum_{K\in\mathcal T_h}
\sum_{\sigma=\pm}
\int_{K^\sigma}
f^\sigma v^\sigma\,dx
+
\sum_{e\in\mathcal E_h^{\circ}}
\int_e
\beta\nabla u\cdot\mathbf n_e
\llbracket v\rrbracket_e\,ds
\notag\\
&\quad
+
\int_\Gamma
\frac{\beta^+}{\kappa}
R_\Gamma(u)[v]\,ds
-
\int_\Gamma
g_2v^-\,ds
+
B_{\partial\Omega}(u,v).
\label{eq:broken_identity}
\end{align}
In particular,
\[
B_{\partial\Omega}(u,v)=0
\]
whenever \(v=0\) on \(\partial\Omega\).

\end{proposition}

\begin{proof}
Applying Green's formula separately on $K^-$ and $K^+$ gives
\[
\sum_{\sigma=\pm}
\int_{K^\sigma}
\beta^\sigma
\nabla u^\sigma\cdot\nabla v^\sigma
=
\sum_{\sigma=\pm}
\int_{K^\sigma}
f^\sigma v^\sigma
+
\sum_{\sigma=\pm}
\int_{\partial K^\sigma}
\beta^\sigma
\partial_{\mathbf n_{K^\sigma}}u^\sigma
v^\sigma.
\]

Summing over all elements produces the interior edge contribution
appearing in \eqref{eq:broken_identity}. The contribution from the
physical interface is
\[
\int_\Gamma
\left(
\beta^-\partial_{\mathbf n}u^-v^-
-
\beta^+\partial_{\mathbf n}u^+v^+
\right)\,ds.
\]

Using the flux jump condition
\[
\beta^-\partial_{\mathbf n}u^-
=
\beta^+\partial_{\mathbf n}u^+
-
g_2,
\]
the integrand in the interface contribution satisfies
\[
\beta^-\partial_{\mathbf n}u^-v^-
-
\beta^+\partial_{\mathbf n}u^+v^+
=
-
\beta^+\partial_{\mathbf n}u^+[v]
-
g_2v^-.
\]

Since
\[
R_\Gamma(u)
=
[u]
-
\kappa\partial_{\mathbf n}u^+,
\]
we have
\[
\partial_{\mathbf n}u^+
=
\frac1\kappa
([u]-R_\Gamma(u)).
\]

Therefore
\[
-
\beta^+\partial_{\mathbf n}u^+[v]
=
-
\frac{\beta^+}{\kappa}
[u][v]
+
\frac{\beta^+}{\kappa}
R_\Gamma(u)[v].
\]

Substituting this identity completes the proof.
\end{proof}

Using the interface condition
\(
R_\Gamma(u)=g_1,
\)
the broken identity becomes
\begin{align}
&\sum_{K\in\mathcal T_h}
\sum_{\sigma=\pm}
\int_{K^\sigma}
\beta^\sigma
\nabla u^\sigma\cdot\nabla v^\sigma
+
\int_\Gamma
\frac{\beta^+}{\kappa}
[u][v]
\notag\\
&=
\sum_{K\in\mathcal T_h}
\sum_{\sigma=\pm}
\int_{K^\sigma}
f^\sigma v^\sigma
+
\sum_{e\in\mathcal E_h^{\circ}}
\int_e
\beta\nabla u\cdot\mathbf n_e
\llbracket v\rrbracket_e
\notag\\
&\quad
+
\int_\Gamma
\frac{\beta^+}{\kappa}
g_1[v]
-
\int_\Gamma
g_2v^-
+
B_{\partial\Omega}(u,v).
\end{align}

Finally, define the residual stabilization by
\[
s_\Gamma(w,v)
=
\delta
\int_\Gamma
\frac{\beta^+}{\kappa}
R_\Gamma(w)R_\Gamma(v)\,ds.
\]
For the exact solution, $R_\Gamma(u)=g_1$, and hence
\[
s_\Gamma(u,v)
=
\delta
\int_\Gamma
\frac{\beta^+}{\kappa}
g_1R_\Gamma(v)\,ds.
\]
\section{Residual-Compatible Local Reconstruction}

We now construct the local approximation on each interface element.
The construction is entirely local and is independent of the global
discretization. Its purpose is to reconstruct a piecewise polynomial
from a prescribed set of residual-compatible degrees of freedom.
The resulting local reconstruction will later serve as the local
building block of the global discontinuous Galerkin method.

\subsection{Geometry of an Interface Element}

Let $\mathcal T_h$ be the shape-regular triangulation introduced in
Section~2. An element $K\in\mathcal T_h$ is called an interface element
if $\Gamma$ intersects the interior of $K$. We denote the set of all
interface elements by
\[
\mathcal T_h^I
=
\{K\in\mathcal T_h:
\Gamma\cap\operatorname{int}(K)\ne\emptyset\}.
\]
By Assumption~\ref{ass:regularity}(3), for sufficiently small $h$,
the interface intersects the boundary of each
$K\in\mathcal T_h^I$ at exactly two distinct points, denoted by
$D$ and $E$.

Following the standard immersed finite element construction, the
interface inside each interface element is approximated by the line
segment joining $D$ and $E$. We denote this segment by
\(
\Gamma_{h,K}:=\overline{DE}.
\)
The global piecewise linear interface is defined by
\[
\Gamma_h
=
\bigcup_{K\in\mathcal T_h^I}\Gamma_{h,K}.
\]

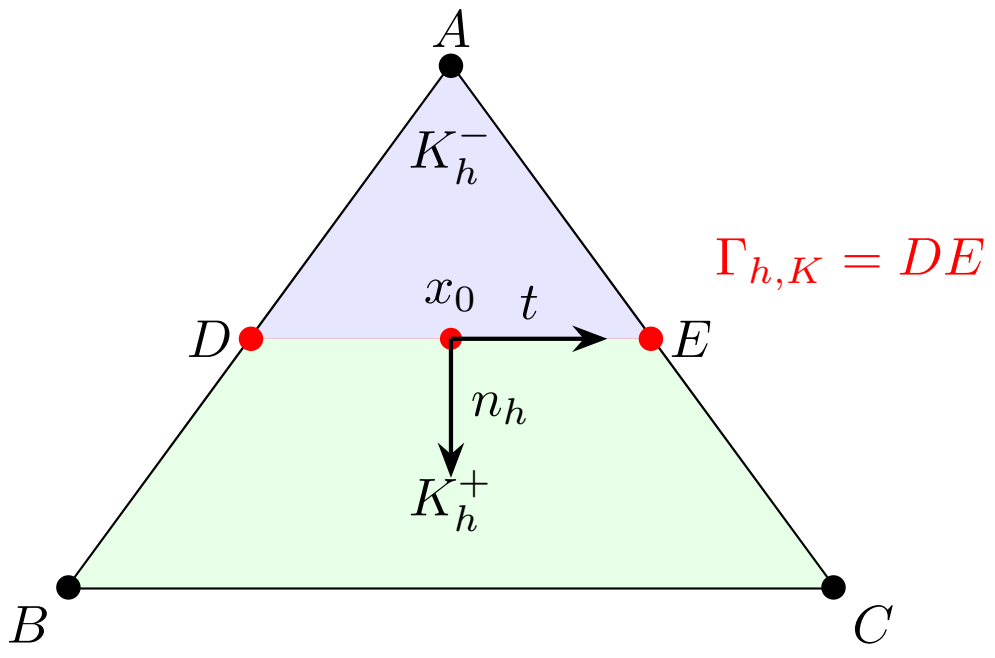
\begin{figure}[htbp]
\centering
\begin{tikzpicture}[scale=1.15,>=Stealth]

\coordinate (A) at (0,3);
\coordinate (B) at (-2.2,0);
\coordinate (C) at (2.2,0);

\coordinate (D) at (-1.15,1.43);
\coordinate (E) at (1.15,1.43);
\coordinate (X0) at (0,1.43);

\draw[thick] (A)--(B)--(C)--cycle;

\draw[very thick,red] (D)--(E);

\fill[blue!10] (A)--(D)--(E)--cycle;
\fill[green!10] (B)--(C)--(E)--(D)--cycle;

\fill (A) circle (2pt);
\fill (B) circle (2pt);
\fill (C) circle (2pt);
\fill[red] (D) circle (2pt);
\fill[red] (E) circle (2pt);
\fill[red] (X0) circle (1.8pt);

\node[above] at (A) {$A$};
\node[below left] at (B) {$B$};
\node[below right] at (C) {$C$};
\node[left] at (D) {$D$};
\node[right] at (E) {$E$};
\node[above,yshift=0.6mm] at (X0) {$x_0$};

\node at (0,2.50) {$K_h^-$};
\node at (0,0.50) {$K_h^+$};

\draw[->,thick] (X0) -- ($(X0)+(0.9,0)$)
node[midway,above] {$t$};

\draw[->,thick] (X0) -- ($(X0)+(0,-0.8)$)
node[midway,right] {$n_h$};

\node[red,above right,xshift=3mm,yshift=2mm]
at (E) {$\Gamma_{h,K}=DE$};
\end{tikzpicture}
\caption{Local geometry of an interface element. The approximate
interface inside \(K\) is the straight segment
\(DE=\Gamma_{h,K}\), which partitions \(K\) into the subregions
\(K_h^{-}\) and \(K_h^{+}\). The point \(x_0\) is the midpoint of
\(DE\). The unit tangent \(t\) is directed from \(D\) to \(E\), and
the unit normal \(n_h\) points from \(K\cap\Omega^{-}\) toward
\(K\cap\Omega^{+}\).}
\label{fig:local_interface_element}
\end{figure}

With reference to Fig.~\ref{fig:local_interface_element}, we label
$D$ and $E$ so that the unit tangent vector is
\[
\mathbf t
=
\frac{E-D}{|E-D|}.
\]
Let $\mathbf x_0$ be the midpoint of $\Gamma_{h,K}$, and let
$\mathbf n_h$ be the unit normal to $\Gamma_{h,K}$ chosen to point
from $K\cap\Omega^-$ toward $K\cap\Omega^+$. Using
$\mathbf x_0$, $\mathbf t$, and $\mathbf n_h$, we introduce the local
coordinates
\begin{equation}
s
=
(\mathbf x-\mathbf x_0)\cdot\mathbf t,
\qquad
r
=
(\mathbf x-\mathbf x_0)\cdot\mathbf n_h.
\label{eq:localcoord}
\end{equation}

Thus, $s$ measures the signed tangential distance from the midpoint
$\mathbf x_0$, while $r$ measures the signed normal distance from the
approximate interface $\Gamma_{h,K}$. The local coordinate system
\eqref{eq:localcoord} will be used throughout the discrete construction.
In particular, all local polynomial spaces, degrees of freedom, and
interpolation operators are defined with respect to these coordinates.

\subsection{Local Approximation Space}

Let $K\in\mathcal T_h^I$ be an interface element. The discrete
interface segment $\Gamma_{h,K}$ partitions $K$ into two polygonal
subregions, denoted by $K_h^-$ and $K_h^+$, corresponding to
$\Omega^-$ and $\Omega^+$, respectively.

For notational convenience, we extend the definition of $K_h^\pm$
to non-interface elements. If
$K\in\mathcal T_h\setminus\mathcal T_h^I$ and
$K\subset\Omega^\sigma$, $\sigma\in\{-,+\}$, we set
\[
K_h^\sigma=K
\]
and take the other subregion to be empty. The same convention applies
to any other mesh element. Thus, whenever a sum over $\sigma=\pm$ is
taken over arbitrary mesh elements, only the nonempty subregion
contributes on a non-interface element.

For an interface element, one of the subregions $K_h^\pm$ is
triangular and the other is quadrilateral. We denote the triangular
subregion by $K_\triangle$ and the quadrilateral subregion by
$K_\square$. The vertices of $K$ are labeled so that $A$ is the unique
mesh vertex belonging to $K_\triangle$, while $B$ and $C$ belong to
$K_\square$.

There are two possible configurations:
\[
\begin{array}{c|cc}
& K_\triangle & K_\square\\ \hline
\text{Type I}  & K_h^- & K_h^+\\
\text{Type II} & K_h^+ & K_h^-
\end{array}
\]

The local approximation is determined by the geometry of the cut.
A linear polynomial is assigned to the triangular subregion, whereas
the polynomial on the quadrilateral subregion is enriched by the
functions $r^2$ and $sr$. Define
\[
W(K)=\operatorname{span}\{r^2,sr\}.
\]
The two enrichment modes supply the two additional coefficients required
to represent the eight local degrees of freedom. Their particular form
is convenient for the residual-compatible construction: both vanish on
$\Gamma_{h,K}$, while the $sr$ mode supplies tangential variation of the
normal derivative and the $r^2$ mode supplies an additional independent
coefficient without altering the interface trace.

The local approximation space is
\[
V(K)
=
\left\{
v=(v^-,v^+):
\;
v^\triangle\in P_1(K_\triangle),
\quad
v^\square\in P_1(K_\square)\oplus W(K)
\right\},
\]
where $v^\triangle$ and $v^\square$ denote the restrictions of $v$
to $K_\triangle$ and $K_\square$, respectively.

Equivalently, for a Type I element,
\[
v^-(s,r)
=
a^-+b^-s+c^-r,
\]
and
\[
v^+(s,r)
=
a^++b^+s+c^+r+Fr^2+Gsr,
\]
whereas for a Type II element,
\[
v^+(s,r)
=
a^++b^+s+c^+r,
\]
and
\[
v^-(s,r)
=
a^-+b^-s+c^-r+Fr^2+Gsr.
\]
In both configurations,
\[
\dim V(K)=8.
\]

The physical jump across the discrete interface is defined by
\[
[v]=v^+-v^-,
\]
and the associated residual operator is
\[
R_{\Gamma_{h,K}}(v)
=
[v]-\kappa\partial_r v^+
\qquad\text{on }\Gamma_{h,K}.
\]
Since the normal coordinate $r$ increases from $K_h^-$ toward
$K_h^+$, we have
\[
\partial_r=\partial_{\mathbf n_h}
\qquad\text{on }\Gamma_{h,K}.
\]
\subsection{Residual-Compatible Degrees of Freedom}

We now define the degrees of freedom associated with the local
approximation space $V(K)$.

The first three degrees of freedom are the vertex values:
\[
N_1(v)=v(A),
\qquad
N_2(v)=v(B),
\qquad
N_3(v)=v(C).
\]

Since the polynomial on the triangular subregion is linear, its values
at the interface endpoints are taken as the next two degrees of freedom:
\[
N_4(v)=v^\triangle(D),
\qquad
N_5(v)=v^\triangle(E).
\]

The residual operator
\[
R_{\Gamma_{h,K}}(v)
=
[v]-\kappa\partial_r v^+
\]
is evaluated at the same interface endpoints:
\[
N_6(v)
=
R_{\Gamma_{h,K}}(v)(D),
\qquad
N_7(v)
=
R_{\Gamma_{h,K}}(v)(E).
\]

The final degree of freedom is the average normal flux jump across the
discrete interface:
\[
N_8(v)
=
\frac{1}{|\Gamma_{h,K}|}
\int_{\Gamma_{h,K}}
[\beta\partial_r v]\,ds.
\]

The local degree-of-freedom map is therefore
\[
N:V(K)\longrightarrow\mathbb R^8,
\qquad
N(v)
=
\bigl(
N_1(v),\ldots,N_8(v)
\bigr)^T.
\]

\subsection{Local Reconstruction}

Given
\[
d=(d_1,\ldots,d_8)^T\in\mathbb R^8,
\]
the local reconstruction problem consists of finding $v\in V(K)$
such that
\[
N_i(v)=d_i,
\qquad i=1,\ldots,8.
\]
The following theorem shows that this reconstruction problem is
well posed.

\begin{theorem}[Local reconstruction]
For every $d\in\mathbb R^8$, there exists a unique function
$v\in V(K)$ satisfying
\[
N_i(v)=d_i,
\qquad i=1,\ldots,8.
\]
\end{theorem}

\begin{proof}
Since the reconstruction problem is linear and
\(
\dim V(K)=8,
\)
it is enough to prove uniqueness. Suppose that
\(
N_i(v)=0,i=1,\ldots,8.
\)
We show that $v\equiv0$.

\medskip
\noindent
\textit{Step 1. Reconstruction of the triangular polynomial.}
The degrees of freedom $N_1$, $N_4$, and $N_5$ are the values of the
linear polynomial $v^\triangle$ at the three non-collinear points
$A$, $D$, and $E$. Since all three values vanish,
\[
v^\triangle\equiv0.
\]

\medskip
\noindent
\textit{Step 2. Reconstruction from the interface residual.}
First consider a Type I element, for which
\[
K_\triangle=K_h^-,
\qquad
K_\square=K_h^+.
\]
Since $v^-\equiv0$, on $\Gamma_{h,K}$, where $r=0$, we have
\[
[v]=v^+=a^++b^+s
\]
and
\[
\partial_r v^+=c^++Gs.
\]
Hence
\[
R_{\Gamma_{h,K}}(v)
=
(a^+-\kappa c^+)
+
(b^+-\kappa G)s.
\]
The conditions
\[
N_6(v)=N_7(v)=0
\]
state that this linear polynomial vanishes at the two distinct
interface endpoints $D$ and $E$. Therefore
\[
a^+=\kappa c^+,
\qquad
b^+=\kappa G.
\]

For a Type II element,
\[
K_\triangle=K_h^+,
\qquad
K_\square=K_h^-.
\]
Now $v^+\equiv0$, and hence, on $\Gamma_{h,K}$,
\[
R_{\Gamma_{h,K}}(v)
=
[v]
=
-v^-
=
-(a^-+b^-s).
\]
Again, $N_6(v)=N_7(v)=0$, and therefore
\(
a^-=b^-=0.
\)

\medskip
\noindent
\textit{Step 3. Reconstruction from the average flux jump.}
For a Type I element,
\[
\partial_r v^+=c^++Gs,
\qquad
\partial_r v^-=0
\qquad\text{on }\Gamma_{h,K}.
\]
Since the tangential coordinate $s$ is centered at the midpoint of
$\Gamma_{h,K}$,
\[
\int_{\Gamma_{h,K}}s\,ds=0.
\]
Thus, $N_8(v)=0$ gives
\[
0
=
\frac{1}{|\Gamma_{h,K}|}
\int_{\Gamma_{h,K}}
[\beta\partial_r v]\,ds
=
\beta^+c^+,
\]
and hence
\(
c^+=0.
\)
Consequently,
\[
a^+=0,
\qquad
b^+=\kappa G.
\]

For a Type II element,
\[
\partial_r v^+=0,
\qquad
\partial_r v^-=c^-+Gs
\qquad\text{on }\Gamma_{h,K}.
\]
Therefore,
\[
0
=
\frac{1}{|\Gamma_{h,K}|}
\int_{\Gamma_{h,K}}
[\beta\partial_r v]\,ds
=
-\beta^-c^-,
\]
so that
\(
c^-=0.
\)

\medskip
\noindent
\textit{Step 4. Reconstruction of the enrichment coefficients.}
For a Type I element, the preceding steps reduce the polynomial on
the quadrilateral subregion to
\[
v^+
=
Fr^2+Gs(\kappa+r).
\]
The remaining vertex conditions
\[
N_2(v)=N_3(v)=0
\]
give
\[
Fr_B^2+Gs_B(\kappa+r_B)=0,
\qquad
Fr_C^2+Gs_C(\kappa+r_C)=0.
\]
By the labeling of the vertices,
\[
r_B,r_C>0,
\qquad
s_B<0<s_C.
\]
Thus, the coefficients of $F$ in the two equations are positive,
whereas the coefficients of $G$ have opposite signs. If $G\ne0$,
the two equations would require $F$ to have opposite signs, which is
impossible. Hence
\(
G=0,
F=0.
\)
Therefore $v^+\equiv0$, and hence $v\equiv0$.

For a Type II element, the preceding steps give
\[
v^-=Fr^2+Gsr.
\]
The conditions at $B$ and $C$ become
\[
Fr_B^2+Gs_Br_B=0,
\qquad
Fr_C^2+Gs_Cr_C=0.
\]
Since
\[
r_B,r_C<0,
\qquad
s_B<0<s_C,
\]
we have
\[
s_Br_B>0,
\qquad
s_Cr_C<0.
\]
Again, the coefficients of $F$ have the same sign, whereas those of
$G$ have opposite signs. Hence $G\ne0$ would force $F$ to have
opposite signs in the two equations. Therefore
\(
G=0,
F=0.
\)
Thus $v^-\equiv0$, and again $v\equiv0$.

We have proved that the kernel of the degree-of-freedom map is
trivial. Since $\dim V(K)=8$, the eight degrees of freedom are
unisolvent, and the reconstruction problem has a unique solution for
every $d\in\mathbb R^8$.
\end{proof}

\subsection{Reconstruction Operator}

By Theorem~3.1, the degree-of-freedom map
\[
N:V(K)\longrightarrow\mathbb R^8
\]
is a linear isomorphism. Its inverse,
\[
\mathcal R_K:=N^{-1}:\mathbb R^8\longrightarrow V(K),
\]
is called the local reconstruction operator. Thus, for
\(
d=(d_1,\ldots,d_8)^T\in\mathbb R^8,
\)
the function
\(
v=\mathcal R_K d
\)
is the unique element of $V(K)$ satisfying
\[
N_i(v)=d_i,
\qquad i=1,\ldots,8.
\]
\subsection{Local Approximation Property}

The approximation property of the local space is independent of the
particular degrees of freedom used to construct its basis. The key
observation is that, for both Type I and Type II interface elements,
\begin{equation}
P_1(K_h^-)\times P_1(K_h^+)
\subset V(K).
\label{eq:brokenP1}
\end{equation}
Indeed, the polynomial space on the triangular subregion is $P_1$,
while the enriched polynomial space on the quadrilateral subregion
contains $P_1$.

\begin{proposition}[Local broken approximation]
Let $K$ be an interface element. Assume that $u^\pm$ admit bounded
extensions
\[
u^{\pm,e}\in H^2(K).
\]
Then there exists $v_K\in V(K)$ such that
\begin{equation}
\sum_{\sigma=\pm}
\left(
\|u^{\sigma,e}-v_K^\sigma\|_{0,K_h^\sigma}
+
h_K
|u^{\sigma,e}-v_K^\sigma|_{1,K_h^\sigma}
\right)
\le
C h_K^2
\sum_{\sigma=\pm}
|u^{\sigma,e}|_{2,K}.
\label{eq:local_broken_approx}
\end{equation}
The constant $C$ is independent of $h_K$ and of the position of the
interface segment inside $K$.
\end{proposition}

\begin{proof}
For each $\sigma\in\{-,+\}$, choose an affine polynomial
$p_K^\sigma\in P_1(K)$ satisfying the standard approximation estimate
\begin{equation}
\|u^{\sigma,e}-p_K^\sigma\|_{0,K}
+
h_K
|u^{\sigma,e}-p_K^\sigma|_{1,K}
\le
C h_K^2
|u^{\sigma,e}|_{2,K}.
\label{eq:whole_element_approx}
\end{equation}
Define
\[
v_K^\sigma
=
p_K^\sigma|_{K_h^\sigma},
\qquad
\sigma=\pm.
\]
By \eqref{eq:brokenP1},
\[
v_K=(v_K^-,v_K^+)\in V(K)
\]
for both Type I and Type II configurations.

Restricting \eqref{eq:whole_element_approx} from $K$ to
$K_h^\sigma$ gives
\[
\|u^{\sigma,e}-v_K^\sigma\|_{0,K_h^\sigma}
+
h_K
|u^{\sigma,e}-v_K^\sigma|_{1,K_h^\sigma}
\le
C h_K^2
|u^{\sigma,e}|_{2,K}.
\]
Summing over $\sigma=\pm$ proves
\eqref{eq:local_broken_approx}.
\end{proof}

\subsection{Uniform Algebraic Reconstruction}

The local reconstruction theorem, Theorem~3.1, guarantees that the
prescribed degrees of freedom determine a unique function in the local
approximation space. We now establish a quantitative version of this
result by showing that the reconstruction depends continuously on the
prescribed degrees of freedom, with constants independent of the
location of the interface.

For classical finite elements, such estimates follow from affine
equivalence between physical and reference elements. In the present
immersed setting, however, the local approximation consists of two
polynomial pieces separated by an interface whose location varies from
element to element. Consequently, affine equivalence is no longer
available. Instead, we establish a uniform reconstruction estimate by
scaling the local coordinates and reorganizing the polynomial
coefficients according to the residual-compatible degrees of freedom.

Introduce the scaled coordinates
\[
\widehat s=\frac{s}{h_K},
\qquad
\widehat r=\frac{r}{h_K},
\]
and set
\[
\lambda_K=\frac{\kappa}{h_K},
\qquad
\epsilon_K=\frac{1}{\lambda_K}
=\frac{h_K}{\kappa}.
\]
For any point $P\in K$, we denote its scaled coordinates by
\[
\widehat P=(\widehat s_P,\widehat r_P).
\]
Here $\widehat P$ denotes only the scaled coordinate pair of $P$ and
does not refer to a reference element.

We treat the two possible interface configurations separately.

\medskip
\noindent
\textit{Type I: $K_h^-=K_\triangle$ and $K_h^+=K_\square$.}

In the scaled coordinates, write
\[
\widehat v^-(\widehat s,\widehat r)
=
\widehat a_1+\widehat a_2\widehat s
+\widehat a_3\widehat r
\]
and
\[
\widehat v^+(\widehat s,\widehat r)
=
\widehat b_1+\widehat b_2\widehat s
+\widehat b_3\widehat r
+\widehat b_4\widehat r^2
+\widehat b_5\widehat s\widehat r.
\]
Since
\[
\kappa\partial_r
=
\lambda_K\partial_{\widehat r},
\]
the residual degrees of freedom naturally contain the factor
$\lambda_K$. We therefore introduce
\[
c_1=\widehat b_1-\lambda_K\widehat b_3,
\qquad
c_2=\widehat b_2-\lambda_K\widehat b_5,
\]
and
\[
c_3=\lambda_K\widehat b_3,
\qquad
c_4=\widehat b_4,
\qquad
c_5=\lambda_K\widehat b_5.
\]
Since $\epsilon_K=\lambda_K^{-1}$, this gives
\[
\widehat v^+
=
c_1+c_2\widehat s
+c_3(1+\epsilon_K\widehat r)
+c_4\widehat r^2
+c_5\widehat s(1+\epsilon_K\widehat r).
\]
Accordingly, define
\[
\mathbf c_K^I
=
\bigl(
\widehat a_1,\widehat a_2,\widehat a_3,
c_1,c_2,c_3,c_4,c_5
\bigr)^T.
\]

Define
\[
G_D^I(v)
=
N_6(v)+\widehat v^-(\widehat D),
\qquad
G_E^I(v)
=
N_7(v)+\widehat v^-(\widehat E),
\]
and
\[
G_F^I(v)
=
\frac{\kappa}{\beta^+}N_8(v)
+
\frac{\beta^-}{\beta^+}\lambda_K\widehat a_3.
\]
We then set
\[
\mathbf G_K^I(v)
=
\bigl(
N_1(v),N_4(v),N_5(v),
G_D^I(v),G_E^I(v),G_F^I(v),
N_2(v),N_3(v)
\bigr)^T.
\]

\medskip
\noindent
\textit{Type II: $K_h^+=K_\triangle$ and $K_h^-=K_\square$.}

Now write
\[
\widehat v^+(\widehat s,\widehat r)
=
\widehat a_1+\widehat a_2\widehat s
+\widehat a_3\widehat r
\]
and
\[
\widehat v^-(\widehat s,\widehat r)
=
\widehat b_1+\widehat b_2\widehat s
+\widehat b_3\widehat r
+\widehat b_4\widehat r^2
+\widehat b_5\widehat s\widehat r.
\]
In this case the normal derivative appearing in
\[
R_{\Gamma_{h,K}}(v)
=
[v]-\kappa\partial_r v^+
\]
belongs to the triangular polynomial. Hence no rescaling of the
enrichment coefficients is needed. We therefore use
\[
\mathbf c_K^{II}
=
\bigl(
\widehat a_1,\widehat a_2,\widehat a_3,
\widehat b_1,\widehat b_2,\widehat b_3,
\widehat b_4,\widehat b_5
\bigr)^T.
\]

On $\widehat r=0$,
\[
R_{\Gamma_{h,K}}(v)
=
\widehat v^+
-
\widehat v^-
-
\lambda_K\partial_{\widehat r}\widehat v^+.
\]
Thus define
\[
G_D^{II}(v)
=
N_6(v)
-
\widehat v^+(\widehat D)
+
\lambda_K\widehat a_3,
\]
\[
G_E^{II}(v)
=
N_7(v)
-
\widehat v^+(\widehat E)
+
\lambda_K\widehat a_3,
\]
and
\[
G_F^{II}(v)
=
-\frac{h_K}{\beta^-}N_8(v)
+
\frac{\beta^+}{\beta^-}\widehat a_3.
\]
Set
\[
\mathbf G_K^{II}(v)
=
\bigl(
N_1(v),N_4(v),N_5(v),
G_D^{II}(v),G_E^{II}(v),G_F^{II}(v),
N_2(v),N_3(v)
\bigr)^T.
\]

We now establish a uniform estimate for both configurations.

\begin{proposition}[Uniform algebraic reconstruction]
\label{prop:uniform_reconstruction}
Assume that Assumption~\ref{ass:regularity}(1),(3)--(5) holds.
For fixed $\kappa>0$, there exists a constant $C>0$, independent of
$h_K$ and of the location of the interface segment inside $K$, such
that
\[
\|\mathbf c_K^I\|_2
\le
C\|\mathbf G_K^I(v)\|_2
\]
for every Type I element, and
\[
\|\mathbf c_K^{II}\|_2
\le
C\|\mathbf G_K^{II}(v)\|_2
\]
for every Type II element.

Consequently, in the scaled variables introduced above, the local
algebraic reconstruction is uniformly bounded with respect to the
mesh size and the interface position.
\end{proposition}

\begin{proof}
We treat the two configurations separately. Throughout the proof,
$\|\cdot\|$ denotes the Euclidean norm $\|\cdot\|_2$.
\medskip

\noindent
\textit{Type I.}
The triangular polynomial is reconstructed from its values at
$A$, $D$, and $E$. In scaled coordinates,
\[
\begin{pmatrix}
1 & \widehat s_A & \widehat r_A\\
1 & \widehat s_D & 0\\
1 & \widehat s_E & 0
\end{pmatrix}
\begin{pmatrix}
\widehat a_1\\
\widehat a_2\\
\widehat a_3
\end{pmatrix}
=
\begin{pmatrix}
N_1(v)\\
N_4(v)\\
N_5(v)
\end{pmatrix}.
\]
The absolute value of the determinant of this matrix equals
$2|\widehat K_\triangle|$. By
Assumption~\ref{ass:regularity}(1),(5), the normalized triangular
subregion has area bounded below uniformly with respect to the
interface position. Hence
\[
|\widehat a_1|
+
|\widehat a_2|
+
|\widehat a_3|
\le
C\bigl(
|N_1(v)|+|N_4(v)|+|N_5(v)|
\bigr).
\]

On the interface $\widehat r=0$,
\[
R_{\Gamma_{h,K}}(v)
=
c_1+c_2\widehat s
-
\widehat v^-(\widehat s,0).
\]
Therefore
\[
c_1+c_2\widehat s_D=G_D^I(v),
\qquad
c_1+c_2\widehat s_E=G_E^I(v).
\]
Moreover,
\[
|\widehat s_E-\widehat s_D|
=
\frac{|DE|}{h_K}.
\]
By Assumption~\ref{ass:regularity}(1),(5), the normalized interface
segment is bounded away from zero, and hence
\[
|\widehat s_E-\widehat s_D|\ge c>0.
\]
The preceding $2\times2$ system is therefore uniformly invertible, so
\[
|c_1|+|c_2|
\le
C\bigl(
|G_D^I(v)|+|G_E^I(v)|
\bigr).
\]

Next, since
\[
\partial_r v^+
=
\frac{1}{h_K}
\left(
\widehat b_3+\widehat b_5\widehat s
\right),
\qquad
\partial_r v^-
=
\frac{1}{h_K}\widehat a_3
\]
on $\Gamma_{h,K}$, and the mean of $\widehat s$ over the centered
interface segment vanishes, we obtain
\[
N_8(v)
=
\frac{1}{h_K}
\left(
\beta^+\widehat b_3
-
\beta^-\widehat a_3
\right).
\]
Thus
\[
c_3
=
\lambda_K\widehat b_3
=
\frac{\kappa}{\beta^+}N_8(v)
+
\frac{\beta^-}{\beta^+}
\lambda_K\widehat a_3
=
G_F^I(v).
\]

It remains to determine $c_4$ and $c_5$. The vertex conditions at
$B$ and $C$ give
\[
Q_K^I
\begin{pmatrix}
c_4\\
c_5
\end{pmatrix}
=
\begin{pmatrix}
H_B^I(v)\\
H_C^I(v)
\end{pmatrix},
\]
where
\[
Q_K^I
=
\begin{pmatrix}
\widehat r_B^2 &
\widehat s_B(1+\epsilon_K\widehat r_B)\\
\widehat r_C^2 &
\widehat s_C(1+\epsilon_K\widehat r_C)
\end{pmatrix},
\]
and
\[
H_P^I(v)
=
N_P(v)
-
c_1-c_2\widehat s_P
-
c_3(1+\epsilon_K\widehat r_P),
\qquad P=B,C,
\]
with $N_B(v)=N_2(v)$ and $N_C(v)=N_3(v)$.

For a Type I element,
\[
\widehat r_B,\widehat r_C>0,
\qquad
\widehat s_B<0<\widehat s_C.
\]
Therefore
\[
\det Q_K^I
=
\widehat r_B^2
\widehat s_C(1+\epsilon_K\widehat r_C)
-
\widehat r_C^2
\widehat s_B(1+\epsilon_K\widehat r_B)
>0.
\]
For fixed $\kappa>0$, the parameter
$\epsilon_K=h_K/\kappa$ remains in a bounded interval. By
Assumption~\ref{ass:regularity}(1),(3)--(5), the admissible normalized
cut configurations form a compact family separated from degenerate
cuts. Since $\det Q_K^I$ is continuous and strictly positive on this
family, there exists $c>0$, independent of $h_K$ and of the interface
position, such that
\[
\det Q_K^I\ge c.
\]
Consequently,
\[
\|(Q_K^I)^{-1}\|\le C,
\]
which yields the required bounds for $c_4$ and $c_5$, and hence for
$\mathbf c_K^I$.

\medskip
\noindent
\textit{Type II.}
Now the triangular polynomial is $\widehat v^+$. The same
interpolation matrix at $A$, $D$, and $E$ gives
\[
|\widehat a_1|
+
|\widehat a_2|
+
|\widehat a_3|
\le
C\bigl(
|N_1(v)|+|N_4(v)|+|N_5(v)|
\bigr).
\]

On $\widehat r=0$,
\[
R_{\Gamma_{h,K}}(v)
=
\widehat v^+(\widehat s,0)
-
\widehat b_1
-
\widehat b_2\widehat s
-
\lambda_K\widehat a_3.
\]
Consequently,
\[
\widehat b_1+\widehat b_2\widehat s_D
=
-G_D^{II}(v),
\qquad
\widehat b_1+\widehat b_2\widehat s_E
=
-G_E^{II}(v).
\]
The same separation estimate for $D$ and $E$ yields
\[
|\widehat b_1|+|\widehat b_2|
\le
C\bigl(
|G_D^{II}(v)|+|G_E^{II}(v)|
\bigr).
\]

The average flux degree of freedom satisfies
\[
N_8(v)
=
\frac{1}{h_K}
\left(
\beta^+\widehat a_3
-
\beta^-\widehat b_3
\right),
\]
again because the mean of $\widehat s$ over the centered interface
segment vanishes. Hence
\[
\widehat b_3
=
-\frac{h_K}{\beta^-}N_8(v)
+
\frac{\beta^+}{\beta^-}\widehat a_3
=
G_F^{II}(v).
\]

It remains to determine the enrichment coefficients
$\widehat b_4$ and $\widehat b_5$. The vertex conditions at $B$ and
$C$ give
\[
Q_K^{II}
\begin{pmatrix}
\widehat b_4\\
\widehat b_5
\end{pmatrix}
=
\begin{pmatrix}
H_B^{II}(v)\\
H_C^{II}(v)
\end{pmatrix},
\]
where
\[
Q_K^{II}
=
\begin{pmatrix}
\widehat r_B^2 & \widehat s_B\widehat r_B\\
\widehat r_C^2 & \widehat s_C\widehat r_C
\end{pmatrix},
\]
and
\[
H_P^{II}(v)
=
N_P(v)
-
\widehat b_1
-
\widehat b_2\widehat s_P
-
\widehat b_3\widehat r_P,
\qquad P=B,C.
\]

For a Type II element,
\[
\widehat r_B,\widehat r_C<0,
\qquad
\widehat s_B<0<\widehat s_C.
\]
Therefore
\[
\det Q_K^{II}
=
\widehat r_B^2\widehat s_C\widehat r_C
-
\widehat r_C^2\widehat s_B\widehat r_B
\]
has a fixed nonzero sign. By
Assumption~\ref{ass:regularity}(1),(3)--(5), the admissible normalized
cut configurations form a compact family separated from degenerate
cuts. Hence there exists $c>0$, independent of $h_K$ and of the
interface position, such that
\[
|\det Q_K^{II}|\ge c.
\]
Thus
\[
\|(Q_K^{II})^{-1}\|\le C,
\]
and the remaining coefficients are uniformly bounded.

Combining the estimates proves the result for both interface
configurations.
\end{proof}
\section{Discontinuous Galerkin Formulation}

The local reconstruction developed in Section~3 provides a
residual-compatible approximation on every interface element.
Since these local reconstructions are performed independently, the
resulting finite element functions are generally discontinuous across
mesh edges. In this section we derive a discontinuous Galerkin
formulation that couples the local reconstructions into a globally
stable discretization.


\subsection{Global Approximation Space}

Let $\mathcal T_h$ be the shape-regular triangulation introduced in
Section~2, and let $\mathcal T_h^I$ denote the set of interface
elements introduced in Section~3.

For each non-interface element
\(
K\in\mathcal T_h\setminus\mathcal T_h^I,
\)
we use the standard linear polynomial space $P_1(K)$. For each
interface element
\(
K\in\mathcal T_h^I,
\)
we use the residual-compatible local space $V(K)$ constructed in
Section~3.

The global approximation space is defined by
\[
V_h
=
\left\{
v\in L^2(\Omega):
\begin{array}{ll}
v|_K\in P_1(K),
& K\in\mathcal T_h\setminus\mathcal T_h^I,\\[1mm]
v|_K\in V(K),
& K\in\mathcal T_h^I,
\end{array}
\quad
v|_{K_1}=v|_{K_2}\ \text{on }e
\ \text{if }K_1,K_2\notin\mathcal T_h^I
\right\}.
\]
Thus, the standard vertex degrees of freedom are identified across an
interior edge shared by two non-interface elements, whereas the local
degrees of freedom associated with an interface element are retained
locally. Consequently, functions in $V_h$ may be discontinuous across
a mesh edge whenever at least one of the neighboring elements is an
interface element.

For the homogeneous Dirichlet problem, we set
\[
V_{h,0}
=
\{v_h\in V_h:v_h=0\text{ on }\partial\Omega\}.
\]

We therefore introduce the set of nonconforming interior edges
\[
\mathcal E_h^{\rm nc}
=
\left\{
e=K_1\cap K_2\in\mathcal E_h^\circ:
K_1\in\mathcal T_h^I
\ \text{or}\
K_2\in\mathcal T_h^I
\right\}.
\]
No discontinuous Galerkin coupling is needed on an interior edge
shared by two non-interface elements, since the standard $P_1$
approximation is conforming there.

For $v\in V_h$, the broken gradient is defined elementwise. On a
non-interface element,
\[
(\nabla_hv)|_K=\nabla(v|_K),
\]
whereas on an interface element $K\in\mathcal T_h^I$,
\[
\nabla_hv
=
\begin{cases}
\nabla v^-,
& \text{in }K_h^-,\\[1mm]
\nabla v^+,
& \text{in }K_h^+.
\end{cases}
\]

For every edge
\[
e=K_1\cap K_2\in\mathcal E_h^{\rm nc},
\]
we use the mesh-edge jump and average notation introduced in
Section~2:
\[
\llbracket v\rrbracket_e
=
v|_{K_1}-v|_{K_2},
\qquad
\{v\}_e
=
\frac12
\left(
v|_{K_1}+v|_{K_2}
\right),
\]
where the unit normal $n_e$ is directed from $K_1$ toward $K_2$ and
is kept fixed throughout.

The double-bracket notation is reserved for jumps across mesh edges.
The single-bracket notation
\[
[v]=v^+-v^-
\]
continues to denote the jump across the physical interface $\Gamma$
or its discrete approximation $\Gamma_h$.

\subsection{From the Broken Identity to the DG Formulation}

The residual-compatible broken identity established in Section~2
provides the starting point for the discrete formulation. Since
functions in $V_h$ may be discontinuous across edges adjacent to
interface elements, the corresponding interior-edge terms are treated
by a symmetric interior-penalty coupling. The physical interface terms
are transferred to the polygonal interface $\Gamma_h$, and the
residual stabilization is added consistently with the interface law.

\subsection{Interior Mesh Edge Contributions}

On an interior edge shared by two non-interface elements, the standard
$P_1$ approximation is conforming and no DG coupling is required.
Hence only the edges in $\mathcal E_h^{\rm nc}$ contribute.

For $e\in\mathcal E_h^{\rm nc}$, the broken identity of Section~2
contains the consistency term
\[
-
\left\langle
\{\beta\nabla u\cdot n_e\},
\llbracket v\rrbracket_e
\right\rangle_e.
\]
Away from an intersection with the physical interface, the exact
normal flux is single-valued across an ordinary mesh edge. Hence
\[
\llbracket\beta\nabla u\cdot n_e\rrbracket_e=0
\qquad\text{a.e. on }e.
\]
The corresponding symmetric consistency and penalty terms are added
in the standard symmetric interior-penalty form defined below.

\subsection{Interface Contributions}

As shown in Section~2, the physical interface contribution to the
broken formulation is
\[
\int_\Gamma
\frac{\beta^+}{\kappa}[u][v]\,ds,
\]
with the corresponding nonhomogeneous data terms
\[
\int_\Gamma
\frac{\beta^+}{\kappa}g_1[v]\,ds
-
\int_\Gamma
g_2v^-\,ds.
\]

For each interface element $K\in\mathcal T_h^I$, recall that
\[
\Gamma_K=K\cap\Gamma
\]
denotes the exact interface segment, whereas $\Gamma_{h,K}$ is its
piecewise linear approximation. In the discrete method,
$\Gamma_K$ is replaced by $\Gamma_{h,K}$.

Accordingly, the discrete counterpart of the physical interface
bilinear form is
\begin{equation}
a_I(w,v)
=
\sum_{K\in\mathcal T_h^I}
\int_{\Gamma_{h,K}}
\frac{\beta^+}{\kappa}[w][v]\,ds.
\label{eq:aI}
\end{equation}
The corresponding nonhomogeneous data contributions are
\begin{equation}
L_{\rm weak}(v)
=
\sum_{K\in\mathcal T_h^I}
\int_{\Gamma_{h,K}}
\frac{\beta^+}{\kappa}g_1^e[v]\,ds
\label{eq:Lweak}
\end{equation}
and
\begin{equation}
L_{\rm flux}(v)
=
-
\sum_{K\in\mathcal T_h^I}
\int_{\Gamma_{h,K}}
g_2^e v^-\,ds,
\label{eq:Lflux}
\end{equation}
where $g_1^e$ and $g_2^e$ denote the extensions of the interface data
specified below.

The physical interface term $a_I$ is inherited directly from the
underlying broken formulation. It is distinct from the residual
stabilization introduced in the next subsection.

\subsection{The Stabilized Bilinear Form}

We now collect the individual contributions derived above into a
single stabilized bilinear form. The broken diffusion term is
\begin{equation}
a_B(w,v)
=
\sum_{K\in\mathcal T_h}
\sum_{\sigma=\pm}
\int_{K_h^\sigma}
\beta^\sigma
\nabla_h w^\sigma\cdot\nabla_h v^\sigma\,dx,
\label{eq:aB}
\end{equation}
where, on a non-interface element, the sum contains only the nonempty
subregion. On an interface element, the polynomial branch, diffusion
coefficient, and extended source are all selected according to the
discrete partition \(K_h^-\cup K_h^+\).  Thus the bulk terms are
evaluated consistently on the same polygonal subregions; the
difference between the physical interface \(\Gamma\) and its chord
approximation \(\Gamma_h\) enters through the interface terms analyzed
in Section~5.

The interior-edge contribution is the symmetric interior-penalty form
\begin{equation}
a_E(w,v)
=
a_C(w,v)+a_S(w,v)+a_P(w,v),
\label{eq:aE}
\end{equation}
where
\[
a_C(w,v)
=
-
\sum_{e\in\mathcal E_h^{\rm nc}}
\int_e
\{\beta\nabla_h w\cdot n_e\}
\llbracket v\rrbracket_e\,ds,
\]
\[
a_S(w,v)
=
-
\sum_{e\in\mathcal E_h^{\rm nc}}
\int_e
\{\beta\nabla_h v\cdot n_e\}
\llbracket w\rrbracket_e\,ds,
\]
and
\[
a_P(w,v)
=
\sum_{e\in\mathcal E_h^{\rm nc}}
\frac{\sigma}{h_e}
\int_e
\beta_e
\llbracket w\rrbracket_e
\llbracket v\rrbracket_e\,ds.
\]
Here $\sigma>0$ is the penalty parameter and $h_e$ is the length of
$e$.

The diffusion weight $\beta_e$ is defined phasewise along each
$e\in\mathcal E_h^{\rm nc}$. Writing
\[
e^\tau=e\cap\Omega^\tau,
\qquad \tau\in\{-,+\},
\]
with empty portions omitted, we set
\[
\beta_e=\beta^\tau
\qquad\text{on }e^\tau.
\]
Thus $\beta_e$ is piecewise constant along $e$ and takes the physical
diffusion coefficient of the corresponding phase.

The physical imperfect-interface contribution $a_I(w,v)$ is given by
\eqref{eq:aI}. In addition, using the residual operator
$R_{\Gamma_{h,K}}$ introduced in Section~3, we define the residual
stabilization by
\begin{equation}
s_\Gamma(w,v)
=
\delta
\sum_{K\in\mathcal T_h^I}
\int_{\Gamma_{h,K}}
\frac{\beta^+}{\kappa}
R_{\Gamma_{h,K}}(w)
R_{\Gamma_{h,K}}(v)\,ds,
\label{eq:sGamma}
\end{equation}
where $\delta>0$ is the stabilization parameter.

The complete bilinear form is therefore
\begin{equation}
A_h(w,v)
=
a_B(w,v)
+
a_I(w,v)
+
a_E(w,v)
+
s_\Gamma(w,v).
\label{eq:Ah}
\end{equation}
The four terms represent, respectively, broken diffusion in the bulk,
the physical imperfect-interface contribution, discontinuous Galerkin
coupling across nonconforming mesh edges, and stabilization of the
discrete interface residual.

\subsection{Discrete Problem}

Let
\[
E^\pm:H^m(\Omega^\pm)\longrightarrow H^m(\mathbb R^2),
\qquad m=2,3,
\]
be bounded extension operators, and define
\[
u^{\pm,e}:=E^\pm u^\pm.
\]
The two extensions $u^{-,e}$ and $u^{+,e}$ are kept distinct.

For each $\tau\in\{-,+\}$, define the corresponding extended source by
\[
f^{\tau,e}
:=
-\nabla\cdot
\left(
\beta^\tau\nabla u^{\tau,e}
\right)
\qquad\text{in }\mathbb R^2.
\]
Since $u^{\tau,e}=u^\tau$ in $\Omega^\tau$, the differential equation
implies
\[
f^{\tau,e}=f^\tau
\qquad\text{in }\Omega^\tau.
\]

Let $U_\Gamma$ be a fixed tubular neighborhood of $\Gamma$ in which
the closest-point projection
\[
p:U_\Gamma\longrightarrow\Gamma
\]
is well defined. For sufficiently small $h$, the discrete interface
$\Gamma_h$ is contained in $U_\Gamma$. For $g$ defined on $\Gamma$,
we use the constant-normal extension
\[
E_\Gamma g(x):=g(p(x)),
\qquad x\in U_\Gamma,
\]
and set
\begin{equation}
g_i^e:=E_\Gamma g_i,
\qquad i=1,2.
\label{eq:interface_data_extension}
\end{equation}

Combining the volumetric and interface contributions, we define the
discrete linear functional by
\begin{equation}
L_h(v)
=
L_{\rm vol}(v)
+
L_{\rm weak}(v)
+
L_{\rm flux}(v)
+
L_{\rm res}(v),
\label{eq:Lh}
\end{equation}
where
\[
L_{\rm vol}(v)
=
\sum_{K\in\mathcal T_h}
\sum_{\tau=\pm}
\left(
f^{\tau,e},v^\tau
\right)_{K_h^\tau},
\]
\[
L_{\rm weak}(v)
=
\sum_{K\in\mathcal T_h^I}
\left\langle
\frac{\beta^+}{\kappa}g_1^e,[v]
\right\rangle_{\Gamma_{h,K}},
\]
\[
L_{\rm flux}(v)
=
-
\sum_{K\in\mathcal T_h^I}
\left\langle
g_2^e,v^-
\right\rangle_{\Gamma_{h,K}},
\]
and
\[
L_{\rm res}(v)
=
\delta
\sum_{K\in\mathcal T_h^I}
\left\langle
\frac{\beta^+}{\kappa}g_1^e,
R_{\Gamma_{h,K}}(v)
\right\rangle_{\Gamma_{h,K}}.
\]
Here, on a non-interface element, the sum over $\tau=\pm$ contains
only the nonempty polygonal subregion.

The four terms represent, respectively, the volumetric forcing, the
nonhomogeneous imperfect-interface condition, the prescribed flux
jump, and the residual stabilization associated with the interface
law.

The residual-compatible immersed discontinuous Galerkin method is:
find
\(
u_h\in V_{h,0}
\)
such that
\begin{equation}
A_h(u_h,v_h)
=
L_h(v_h),
\qquad
\forall v_h\in V_{h,0}.
\label{eq:discrete_problem}
\end{equation}

\section{Stability and Error Analysis}

In this section we establish the stability and convergence properties of
the residual-compatible immersed discontinuous Galerkin method. Since
the discrete formulation replaces the exact interface segment
\(\Gamma_K\) by its piecewise linear approximation
\(\Gamma_{h,K}\), the analysis involves both geometric consistency and
approximation properties of the discrete space.

We begin with the geometric estimates associated with the replacement
of \(\Gamma_K\) by \(\Gamma_{h,K}\).

\subsection{Geometric Consistency}

For each interface element $K\in\mathcal T_h^I$, let
\[
\Gamma_K=K\cap\Gamma
\]
denote the exact interface segment, and let $\Gamma_{h,K}$ denote its
piecewise linear approximation introduced in Section~3.

Let $\mathbf n$ denote the unit normal to $\Gamma_K$, directed from
$\Omega^-$ toward $\Omega^+$, and let $\mathbf n_h$ denote the
constant unit normal to $\Gamma_{h,K}$ with the same orientation.

By Assumption~\ref{ass:regularity}(1)--(3), for sufficiently small
$h$, the curved segment $\Gamma_K$ may be represented as a graph over
$\Gamma_{h,K}$. More precisely, using the local coordinates
$(s,r)$ introduced in Section~3, there exists a function $\eta_K$
such that
\[
\Gamma_K
=
\left\{
\mathbf x_0+s\mathbf t+\eta_K(s)\mathbf n_h:
\mathbf x_0+s\mathbf t\in\Gamma_{h,K}
\right\}.
\]
Since $\Gamma$ is of class $C^2$ and the endpoints of
$\Gamma_K$ and $\Gamma_{h,K}$ coincide, the standard arc--chord
estimates give
\[
\|\eta_K\|_{L^\infty(\Gamma_{h,K})}
\le
C h_K^2,
\qquad
\|\eta_K'\|_{L^\infty(\Gamma_{h,K})}
\le
C h_K.
\]
Consequently,
\[
\operatorname{dist}(\Gamma_K,\Gamma_{h,K})
\le
C h_K^2,
\qquad
\sup_{\mathbf x\in\Gamma_K}
|\mathbf n(\mathbf x)-\mathbf n_h|
\le
C h_K,
\]
where $C$ is independent of $h_K$ and of the position of the
interface relative to the background mesh.

These estimates will be used below to compare interface quantities on
$\Gamma$ and $\Gamma_h$.

\subsection{Mesh-Dependent Energy Norm}

We next introduce the mesh-dependent energy quantity associated with
the discrete bilinear form. For $v\in V_h$, define
\begin{equation}
\|v\|_h^2
=
|v|_B^2
+
|v|_E^2
+
|v|_I^2
+
|v|_R^2,
\label{eq:energy_norm}
\end{equation}
where
\[
|v|_B^2
=
\sum_{K\in\mathcal T_h}
\sum_{\tau=\pm}
\int_{K_h^\tau}
\beta^\tau
|\nabla_h v^\tau|^2\,dx,
\]
\[
|v|_E^2
=
\sum_{e\in\mathcal E_h^{\rm nc}}
\frac{\sigma}{h_e}
\int_e
\beta_e
\llbracket v\rrbracket_e^2\,ds,
\]
\[
|v|_I^2
=
\sum_{K\in\mathcal T_h^I}
\frac{\beta^+}{\kappa}
\int_{\Gamma_{h,K}}
[v]^2\,ds,
\]
and
\[
|v|_R^2
=
\delta
\sum_{K\in\mathcal T_h^I}
\frac{\beta^+}{\kappa}
\int_{\Gamma_{h,K}}
R_{\Gamma_{h,K}}(v)^2\,ds.
\]

On $V_{h,0}$, $\|\cdot\|_h$ is a norm. The four terms correspond,
respectively, to the broken diffusion energy, the interior-penalty
coupling, the imperfect-interface contribution, and the residual
stabilization. Thus $\|\cdot\|_h$ is naturally associated with the
decomposition
\[
A_h=a_B+a_E+a_I+s_\Gamma.
\]

For the continuity analysis, we also introduce the augmented
mesh-dependent norm
\begin{equation}
\|v\|_{h,*}^2
=
\|v\|_h^2
+
\sum_{e\in\mathcal E_h^{\rm nc}}
h_e
\int_e
\frac{1}{\beta_e}
\left|
\{\beta\nabla_h v\cdot n_e\}
\right|^2\,ds.
\label{eq:augmented_energy_norm}
\end{equation}
The additional term controls the averaged normal flux appearing in
the interior-edge consistency terms.

\subsection{Continuity}

We first establish the uniform inverse trace estimate needed in the
continuity and coercivity arguments.

\begin{lemma}[Uniform inverse trace inequality]
\label{lem:inverse_trace}
For fixed $\kappa>0$, there exists a constant $C_{\rm tr}>0$,
independent of the mesh size $h$ and of the position of the interface
relative to the background mesh, such that
\begin{equation}
\sum_{e\in\mathcal E_h^{\rm nc}}
h_e
\int_e
\frac{1}{\beta_e}
\left|
\{\beta\nabla_h v\cdot n_e\}
\right|^2\,ds
\le
C_{\rm tr}|v|_B^2,
\qquad v\in V_h.
\label{eq:inverse_trace}
\end{equation}
The constant may depend on $\kappa$, the diffusion coefficients, and
the shape-regularity constant of the mesh.
\end{lemma}

\begin{proof}
On a non-interface element, the required local estimate follows from
the standard polynomial inverse trace inequality.

Consider an interface element $K$. After scaling the local coordinates
by $h_K$, the normalized local reconstruction introduced in
Section~3 depends only on the normalized cut geometry and on the
parameter
\[
\epsilon_K=\frac{h_K}{\kappa}.
\]
For fixed $\kappa>0$, Assumption~\ref{ass:regularity}(1),(3)--(5)
implies that the admissible normalized cut geometries, together with
$\epsilon_K$, range over a compact parameter family separated from
degenerate configurations. By
Proposition~\ref{prop:uniform_reconstruction}, the normalized local
reconstruction is uniformly bounded over this family.

The one-sided edge flux seminorm and the bulk gradient seminorm are
continuous seminorms on the resulting finite-dimensional family of
local functions. Moreover, the kernel of the bulk gradient seminorm
is contained in the kernel of the edge flux seminorm: if
$\nabla_h v=0$ on both subregions, then $v$ is constant on each
subregion, and hence its one-sided normal flux vanishes on every
element edge. Therefore, after quotienting out the kernel of the
bulk gradient seminorm, finite-dimensional norm equivalence gives a
bound of the edge flux seminorm by the bulk gradient seminorm.
By Proposition~\ref{prop:uniform_reconstruction} and the compactness
of the admissible normalized parameter family, the corresponding
constant can be chosen uniformly with respect to the interface
position. Scaling back to the physical element gives
\[
\sum_{\substack{
e\in\mathcal E_h^{\rm nc}\\
e\subset\partial K}}
h_e
\int_e
\frac{1}{\beta_e}
\left|
\beta\nabla_h v|_K\cdot n_e
\right|^2\,ds
\le
C
\sum_{\tau=\pm}
\int_{K_h^\tau}
\beta^\tau|\nabla_hv^\tau|^2\,dx.
\]

For an interior edge $e=K_1\cap K_2$, we have
\[
\left|
\{\beta\nabla_hv\cdot n_e\}
\right|^2
\le
\frac12
\left(
\left|
\beta\nabla_hv|_{K_1}\cdot n_e
\right|^2
+
\left|
\beta\nabla_hv|_{K_2}\cdot n_e
\right|^2
\right).
\]
Therefore, summing the local estimates over
$e\in\mathcal E_h^{\rm nc}$ and using the uniformly bounded number
of edges per element yields
\[
\sum_{e\in\mathcal E_h^{\rm nc}}
h_e
\int_e
\frac{1}{\beta_e}
\left|
\{\beta\nabla_h v\cdot n_e\}
\right|^2\,ds
\le
C_{\rm tr}|v|_B^2.
\]
\end{proof}

We can now establish continuity of the discrete bilinear form.

\begin{proposition}[Continuity]
\label{prop:continuity}
There exists a constant $C>0$, independent of the mesh size $h$,
such that
\begin{equation}
|A_h(w,v)|
\le
C\|w\|_{h,*}\|v\|_h,
\qquad
\forall\,w,v\in V_h.
\label{eq:continuity}
\end{equation}
The constant may depend on the fixed penalty parameter $\sigma$,
the diffusion coefficients, $\kappa$, $\delta$, and the
shape-regularity constant of the mesh.
\end{proposition}

\begin{proof}
Recall that
\[
A_h(w,v)
=
a_B(w,v)+a_E(w,v)+a_I(w,v)+s_\Gamma(w,v).
\]
By the Cauchy--Schwarz inequality,
\[
|a_B(w,v)|
\le
|w|_B|v|_B,
\qquad
|a_I(w,v)|
\le
|w|_I|v|_I,
\]
and
\[
|s_\Gamma(w,v)|
\le
|w|_R|v|_R.
\]

It remains to estimate the interior-edge contribution. From the
definition of $a_E$,
\[
\begin{aligned}
a_E(w,v)
={}&
-
\sum_{e\in\mathcal E_h^{\rm nc}}
\int_e
\{\beta\nabla_h w\cdot n_e\}
\llbracket v\rrbracket_e\,ds
\\
&-
\sum_{e\in\mathcal E_h^{\rm nc}}
\int_e
\{\beta\nabla_h v\cdot n_e\}
\llbracket w\rrbracket_e\,ds
\\
&+
\sum_{e\in\mathcal E_h^{\rm nc}}
\frac{\sigma}{h_e}
\int_e
\beta_e
\llbracket w\rrbracket_e
\llbracket v\rrbracket_e\,ds .
\end{aligned}
\]

For the first consistency term, the weighted Cauchy--Schwarz
inequality gives
\[
\begin{aligned}
&
\left|
\sum_{e\in\mathcal E_h^{\rm nc}}
\int_e
\{\beta\nabla_h w\cdot n_e\}
\llbracket v\rrbracket_e\,ds
\right|
\\
&\qquad\le
\left(
\sum_{e\in\mathcal E_h^{\rm nc}}
h_e
\int_e
\frac{1}{\beta_e}
\left|
\{\beta\nabla_h w\cdot n_e\}
\right|^2\,ds
\right)^{1/2}
\\
&\qquad\qquad\times
\left(
\sum_{e\in\mathcal E_h^{\rm nc}}
\frac{1}{h_e}
\int_e
\beta_e
\llbracket v\rrbracket_e^2\,ds
\right)^{1/2}
\\
&\qquad\le
C\|w\|_{h,*}\|v\|_h.
\end{aligned}
\]

For the second consistency term,
Lemma~\ref{lem:inverse_trace} gives
\[
\begin{aligned}
&
\left|
\sum_{e\in\mathcal E_h^{\rm nc}}
\int_e
\{\beta\nabla_h v\cdot n_e\}
\llbracket w\rrbracket_e\,ds
\right|
\\
&\qquad\le
\left(
\sum_{e\in\mathcal E_h^{\rm nc}}
h_e
\int_e
\frac{1}{\beta_e}
\left|
\{\beta\nabla_h v\cdot n_e\}
\right|^2\,ds
\right)^{1/2}
\\
&\qquad\qquad\times
\left(
\sum_{e\in\mathcal E_h^{\rm nc}}
\frac{1}{h_e}
\int_e
\beta_e
\llbracket w\rrbracket_e^2\,ds
\right)^{1/2}
\\
&\qquad\le
C|v|_B|w|_E
\le
C\|w\|_{h,*}\|v\|_h.
\end{aligned}
\]

Finally, the penalty term satisfies
\[
\left|
\sum_{e\in\mathcal E_h^{\rm nc}}
\frac{\sigma}{h_e}
\int_e
\beta_e
\llbracket w\rrbracket_e
\llbracket v\rrbracket_e\,ds
\right|
\le
|w|_E|v|_E.
\]

Combining these estimates yields
\[
|A_h(w,v)|
\le
C\|w\|_{h,*}\|v\|_h.
\]
\end{proof}

\subsection{Coercivity}

We next establish coercivity of the discrete bilinear form.

\begin{proposition}[Coercivity]
\label{prop:coercivity}
Assume that
\[
\sigma>2C_{\rm tr}.
\]
Then there exists a constant $c_0>0$, independent of $h$ and of the
position of the interface relative to the background mesh, such that
\begin{equation}
A_h(v,v)
\ge
c_0\|v\|_h^2,
\qquad
\forall\,v\in V_{h,0}.
\label{eq:coercivity}
\end{equation}
\end{proposition}

\begin{proof}
By the definition of $A_h$,
\[
A_h(v,v)
=
|v|_B^2
+
|v|_E^2
+
|v|_I^2
+
|v|_R^2
-
2
\sum_{e\in\mathcal E_h^{\rm nc}}
\int_e
\{\beta\nabla_hv\cdot n_e\}
\llbracket v\rrbracket_e\,ds.
\]
By the weighted Cauchy--Schwarz inequality and
Lemma~\ref{lem:inverse_trace},
\[
\begin{aligned}
2
\left|
\sum_{e\in\mathcal E_h^{\rm nc}}
\int_e
\{\beta\nabla_hv\cdot n_e\}
\llbracket v\rrbracket_e\,ds
\right|
&\le
2C_{\rm tr}^{1/2}|v|_B
\left(
\sum_{e\in\mathcal E_h^{\rm nc}}
\frac{1}{h_e}
\int_e
\beta_e
\llbracket v\rrbracket_e^2\,ds
\right)^{1/2}
\\
&=
2\left(\frac{C_{\rm tr}}{\sigma}\right)^{1/2}
|v|_B|v|_E.
\end{aligned}
\]
Young's inequality therefore gives
\[
2
\left|
\sum_{e\in\mathcal E_h^{\rm nc}}
\int_e
\{\beta\nabla_hv\cdot n_e\}
\llbracket v\rrbracket_e\,ds
\right|
\le
\frac12|v|_B^2
+
\frac{2C_{\rm tr}}{\sigma}|v|_E^2.
\]
Consequently,
\[
A_h(v,v)
\ge
\frac12|v|_B^2
+
\left(
1-\frac{2C_{\rm tr}}{\sigma}
\right)|v|_E^2
+
|v|_I^2
+
|v|_R^2.
\]
Since $\sigma>2C_{\rm tr}$, it follows that
\[
A_h(v,v)
\ge
c_0\|v\|_h^2
\]
for some $c_0>0$ independent of $h$ and of the interface position.
\end{proof}

Since $\|\cdot\|_h$ is a norm on $V_{h,0}$,
Proposition~\ref{prop:coercivity} implies that the discrete problem
\eqref{eq:discrete_problem} admits a unique solution.
\subsection{Consistency Analysis}

We now estimate the consistency error caused by replacing the exact
interface $\Gamma$ by its piecewise linear approximation $\Gamma_h$.

Recall from Section~4.6 the bounded extension operators
\[
E^\pm:H^m(\Omega^\pm)\longrightarrow H^m(\mathbb R^2),
\qquad m=2,3,
\]
and write
\[
u^{\pm,e}=E^\pm u^\pm.
\]
Let $U_\Gamma$ be a fixed tubular neighborhood of $\Gamma$ containing
$\Gamma_h$ for sufficiently small $h$, and let
\[
p:U_\Gamma\longrightarrow\Gamma
\]
denote the closest-point projection. For $g\in H^1(\Gamma)$, we use
the constant-normal extension
\[
E_\Gamma g(x)=g(p(x)),
\qquad x\in U_\Gamma,
\]
and set
\begin{equation}
g_i^e:=E_\Gamma g_i=g_i\circ p,
\qquad i=1,2.
\label{eq:data_extension}
\end{equation}

Recall also that the extension $u^{\sigma,e}$ induces the extended
source
\begin{equation}
f^{\sigma,e}
=
-\nabla\cdot
\bigl(\beta^\sigma\nabla u^{\sigma,e}\bigr).
\label{eq:extended_source_consistency}
\end{equation}
On each interface element $K$, the discrete bulk terms are evaluated
on the polygonal partition $K_h^-\cup K_h^+$ using the same label
$\sigma$ for $\beta^\sigma$, $u^{\sigma,e}$, and $f^{\sigma,e}$.
Thus
\[
a_{B,K}(u^e,v_h)
=
\sum_{\sigma=\pm}
\int_{K_h^\sigma}
\beta^\sigma
\nabla u^{\sigma,e}\cdot\nabla v_h^\sigma\,dx,
\]
and
\[
L_{{\rm vol},K}(v_h)
=
\sum_{\sigma=\pm}
\int_{K_h^\sigma}
f^{\sigma,e}v_h^\sigma\,dx,
\]
where
\[
u^e=(u^{-,e},u^{+,e}).
\]

To interpret the discrete bilinear form with the extended exact
solution as its first argument, define
\[
H_h^2
:=
\left\{
v=(v^-,v^+):
v^\sigma|_{K_h^\sigma}\in H^2(K_h^\sigma)
\text{ for every nonempty }K_h^\sigma,\;
K\in\mathcal T_h,\ \sigma=\pm
\right\},
\]
and set
\begin{equation}
V(h):=V_h+H_h^2.
\label{eq:extended_discrete_space}
\end{equation}
All traces appearing in the definition of $A_h$ are then well defined,
and we extend the bilinear form by the same formula to
\begin{equation}
A_h:V(h)\times V_h\longrightarrow\mathbb R.
\label{eq:extended_bilinear_form}
\end{equation}
We also extend the mesh-dependent quantities
$\|\cdot\|_h$ and $\|\cdot\|_{h,*}$ to $V(h)$ by the same
formulas as in \eqref{eq:energy_norm}--\eqref{eq:augmented_energy_norm}.
With this convention, the proof of Proposition~\ref{prop:continuity}
applies without change to give
\[
 |A_h(w,v_h)|
 \le C\|w\|_{h,*}\|v_h\|_h,
 \qquad
 w\in V(h),\quad v_h\in V_h .
\]
In particular, $u^e\in V(h)$.

\begin{remark}
The extensions $u^{\sigma,e}$ are needed because the discrete
subregions $K_h^\sigma$ do not in general coincide with
$K\cap\Omega^\sigma$. Thus a portion of $K_h^\sigma$ may lie outside
the physical domain of definition of $u^\sigma$, so that
$A_h(u,v_h)$ is not literally well defined. The extensions
$u^{\sigma,e}$ provide both branches on the polygonal partition and
allow $A_h(u^e,v_h)$ to be defined without ambiguity.
\end{remark}

For $v_h\in V_h$, define the consistency functional by
\begin{equation}
\mathcal E_h(v_h)
=
A_h(u^e,v_h)-L_h(v_h).
\label{eq:consistency_functional}
\end{equation}

Applying Green's formula separately on $K_h^-$ and $K_h^+$, the
volume terms cancel because
\[
f^{\sigma,e}
=
-\nabla\cdot
\bigl(\beta^\sigma\nabla u^{\sigma,e}\bigr)
\]
on the same polygonal subregion $K_h^\sigma$. The contribution on
$\Gamma_{h,K}$ is
\[
\beta^-\partial_{n_h}u^{-,e}v_h^-
-
\beta^+\partial_{n_h}u^{+,e}v_h^+
=
-\beta^+\partial_{n_h}u^{+,e}[v_h]
-
[\beta\partial_{n_h}u^e]v_h^-.
\]
Combining the first term with the discrete imperfect-interface term
gives
\[
-\beta^+\partial_{n_h}u^{+,e}[v_h]
+
\frac{\beta^+}{\kappa}[u^e][v_h]
=
\frac{\beta^+}{\kappa}
R_{\Gamma_{h,K}}(u^e)[v_h].
\]

Define, on $\Gamma_h$,
\begin{equation}
\rho_1
=
R_{\Gamma_h}(u^e)-g_1^e
=
u^{+,e}-u^{-,e}
-\kappa\nabla u^{+,e}\cdot n_h
-g_1^e,
\label{eq:rho1}
\end{equation}
and
\begin{equation}
\rho_2
=
[\beta\partial_{n_h}u^e]-g_2^e
=
\beta^+\nabla u^{+,e}\cdot n_h
-
\beta^-\nabla u^{-,e}\cdot n_h
-g_2^e.
\label{eq:rho2}
\end{equation}
Then
\begin{equation}
\mathcal E_h(v_h)
=
\mathcal E_{\rm law}(v_h)
+
\mathcal E_{\rm flux}(v_h)
+
\mathcal E_{\rm res}(v_h),
\label{eq:consistency_identity}
\end{equation}
where
\[
\mathcal E_{\rm law}(v_h)
=
\sum_{K\in\mathcal T_h^I}
\left\langle
\frac{\beta^+}{\kappa}\rho_1,
[v_h]
\right\rangle_{\Gamma_{h,K}},
\]
\[
\mathcal E_{\rm flux}(v_h)
=
-
\sum_{K\in\mathcal T_h^I}
\left\langle
\rho_2,v_h^-
\right\rangle_{\Gamma_{h,K}},
\]
and
\[
\mathcal E_{\rm res}(v_h)
=
\delta
\sum_{K\in\mathcal T_h^I}
\left\langle
\frac{\beta^+}{\kappa}\rho_1,
R_{\Gamma_{h,K}}(v_h)
\right\rangle_{\Gamma_{h,K}}.
\]
Thus no separate skin-region term occurs in the consistency identity:
the polygonal bulk terms cancel exactly because the coefficient,
solution extension, and source extension use the same polygonal-side
classification.

\begin{lemma}[Transport between $\Gamma$ and $\Gamma_h$]
\label{lem:interface_transport}
Under Assumption~\ref{ass:regularity}(1)--(3), for sufficiently small
$h$,
\[
\sup_{x\in\Gamma_h}|x-p(x)|
\le Ch^2,
\qquad
\|n_h-n\circ p\|_{L^\infty(\Gamma_h)}
\le Ch.
\]
Moreover, for every $w\in H^1(U_\Gamma)$,
\[
\|w-w\circ p\|_{L^2(\Gamma_h)}
\le
Ch\|w\|_{H^1(U_\Gamma)}.
\]
For sufficiently small $h$, the closest-point projection
$p:\Gamma_h\to\Gamma$ is bijective, and the corresponding
line-element Jacobian $J_h$ satisfies
\[
ds_h(p^{-1}(y))=J_h(y)\,ds(y),
\qquad
c\le J_h\le C,
\]
with constants independent of $h$. Consequently,
\[
\|w\circ p\|_{L^2(\Gamma_h)}
\le
C\|w\|_{L^2(\Gamma)}
\qquad
\forall\,w\in L^2(\Gamma).
\]
\end{lemma}

\begin{proof}
For $x\in\Gamma_h$, write
\[
x=p(x)+d(x)n(p(x)),
\qquad
|d(x)|\le Ch^2.
\]
The fundamental theorem of calculus along the normal segment joining
$p(x)$ to $x$ gives
\[
w(x)-w(p(x))
=
\int_0^{d(x)}
\nabla w\bigl(p(x)+tn(p(x))\bigr)
\cdot n(p(x))\,dt.
\]
Hence
\[
|w(x)-w(p(x))|^2
\le
|d(x)|
\int_0^{|d(x)|}
\left|
\nabla w\bigl(p(x)+tn(p(x))\bigr)
\right|^2\,dt.
\]
Integration over $\Gamma_h$, followed by the use of tubular
coordinates, yields
\[
\|w-w\circ p\|_{L^2(\Gamma_h)}
\le
Ch\|w\|_{H^1(U_\Gamma)}.
\]
The remaining estimates follow from the arc--chord estimates of
Section~5.1 and the uniform equivalence of the line elements on
$\Gamma$ and $\Gamma_h$.
\end{proof}

\begin{lemma}[Imperfect-contact residual]
\label{lem:law_residual}
Assume that
\[
u^\pm\in H^2(\Omega^\pm),
\qquad
g_1\in H^1(\Gamma).
\]
Then
\[
\|\rho_1\|_{L^2(\Gamma_h)}
\le
Ch
\left(
\|u^-\|_{H^2(\Omega^-)}
+
\|u^+\|_{H^2(\Omega^+)}
+
\|g_1\|_{H^1(\Gamma)}
\right).
\]
\end{lemma}

\begin{proof}
For $x\in\Gamma_h$, set $y=p(x)$. Since
\[
u^+(y)-u^-(y)
-\kappa\nabla u^+(y)\cdot n(y)
=
g_1(y)
\]
and $g_1^e(x)=g_1(y)$, we obtain
\[
\begin{aligned}
\rho_1(x)
={}&
\bigl(u^{+,e}(x)-u^+(y)\bigr)
-
\bigl(u^{-,e}(x)-u^-(y)\bigr)
\\
&-
\kappa
\bigl(
\nabla u^{+,e}(x)-\nabla u^+(y)
\bigr)\cdot n_h
\\
&-
\kappa\nabla u^+(y)\cdot
\bigl(n_h-n(y)\bigr).
\end{aligned}
\]
The transport estimates of Lemma~\ref{lem:interface_transport}, the
normal estimate, the trace theorem, and the boundedness of the
extension operators give the stated result.
\end{proof}

\begin{lemma}[Flux-jump residual]
\label{lem:flux_residual}
Assume that
\[
u^\pm\in H^2(\Omega^\pm),
\qquad
g_2\in H^1(\Gamma).
\]
Then
\[
\|\rho_2\|_{L^2(\Gamma_h)}
\le
Ch
\left(
\|u^-\|_{H^2(\Omega^-)}
+
\|u^+\|_{H^2(\Omega^+)}
+
\|g_2\|_{H^1(\Gamma)}
\right).
\]
\end{lemma}

\begin{proof}
For $x\in\Gamma_h$, set $y=p(x)$. Since
\[
\beta^+\nabla u^+(y)\cdot n(y)
-
\beta^-\nabla u^-(y)\cdot n(y)
=
g_2(y)
\]
and $g_2^e(x)=g_2(y)$, we have
\[
\begin{aligned}
\rho_2(x)
={}&
\beta^+
\bigl(
\nabla u^{+,e}(x)-\nabla u^+(y)
\bigr)\cdot n_h
\\
&-
\beta^-
\bigl(
\nabla u^{-,e}(x)-\nabla u^-(y)
\bigr)\cdot n_h
\\
&+
\bigl(
\beta^+\nabla u^+(y)
-
\beta^-\nabla u^-(y)
\bigr)
\cdot
\bigl(n_h-n(y)\bigr).
\end{aligned}
\]
Applying Lemma~\ref{lem:interface_transport}, the normal estimate, the
trace theorem, and the boundedness of the extension operators gives
the stated result.
\end{proof}

\begin{proposition}[Geometric consistency estimate]
\label{prop:geometric_consistency}
Assume that
\[
u^\pm\in H^3(\Omega^\pm),
\qquad
g_1,g_2\in H^1(\Gamma).
\]
Then there exists a constant $C>0$, independent of $h$ and of the
position of the interface relative to the background mesh, such that
\begin{equation}
|\mathcal E_h(v_h)|
\le
Ch
\left(
\|u^-\|_{H^3(\Omega^-)}
+
\|u^+\|_{H^3(\Omega^+)}
+
\|g_1\|_{H^1(\Gamma)}
+
\|g_2\|_{H^1(\Gamma)}
\right)
\|v_h\|_h
\label{eq:geometric_consistency}
\end{equation}
for every $v_h\in V_{h,0}$.
\end{proposition}

\begin{proof}
For the imperfect-contact contribution, the Cauchy--Schwarz
inequality and Lemma~\ref{lem:law_residual} give
\[
\begin{aligned}
|\mathcal E_{\rm law}(v_h)|
&\le
\left(
\sum_{K\in\mathcal T_h^I}
\frac{\beta^+}{\kappa}
\|\rho_1\|_{L^2(\Gamma_{h,K})}^2
\right)^{1/2}
|v_h|_I
\\
&\le
Ch
\left(
\|u^-\|_{H^2(\Omega^-)}
+
\|u^+\|_{H^2(\Omega^+)}
+
\|g_1\|_{H^1(\Gamma)}
\right)
\|v_h\|_h.
\end{aligned}
\]

We next estimate the flux contribution. For each
$K\in\mathcal T_h^I$, set
\[
\overline v_K^-
=
\frac{1}{|\Gamma_{h,K}|}
\int_{\Gamma_{h,K}}v_h^-\,ds
\]
and write
\[
v_h^-
=
\bigl(v_h^--\overline v_K^-\bigr)
+
\overline v_K^-.
\]
Accordingly,
\[
\mathcal E_{\rm flux}(v_h)
=
\mathcal E_{\rm flux}^0(v_h)
+
\mathcal E_{\rm flux}^m(v_h),
\]
where
\[
\mathcal E_{\rm flux}^0(v_h)
=
-
\sum_{K\in\mathcal T_h^I}
\left\langle
\rho_2,
v_h^--\overline v_K^-
\right\rangle_{\Gamma_{h,K}},
\]
and
\[
\mathcal E_{\rm flux}^m(v_h)
=
-
\sum_{K\in\mathcal T_h^I}
\overline v_K^- r_K,
\qquad
r_K
=
\int_{\Gamma_{h,K}}\rho_2\,ds.
\]

For the fluctuation part, the local trace--Poincar\'e estimate gives
\[
\|v_h^--\overline v_K^-\|_{L^2(\Gamma_{h,K})}
\le
Ch_K^{1/2}
|v_h^-|_{H^1(K_h^-)}.
\]
Hence, by Lemma~\ref{lem:flux_residual},
\[
\begin{aligned}
|\mathcal E_{\rm flux}^0(v_h)|
&\le
C
\left(
\sum_{K\in\mathcal T_h^I}
h_K
\|\rho_2\|_{L^2(\Gamma_{h,K})}^2
\right)^{1/2}
|v_h|_B
\\
&\le
Ch^{3/2}
\left(
\|u^-\|_{H^2(\Omega^-)}
+
\|u^+\|_{H^2(\Omega^+)}
+
\|g_2\|_{H^1(\Gamma)}
\right)
\|v_h\|_h.
\end{aligned}
\]

It remains to estimate the mean part. Let $S_K$ denote the skin
region enclosed by $\Gamma_K$ and $\Gamma_{h,K}$, and define
\[
q^e
=
\beta^+\nabla u^{+,e}
-
\beta^-\nabla u^{-,e}.
\]
Since $\Gamma_K$ and $\Gamma_{h,K}$ have the same endpoints, the
divergence theorem on $S_K$ gives, for a sign
$\varepsilon_K\in\{-1,1\}$ depending only on the relative orientation,
\[
\int_{\Gamma_{h,K}}q^e\cdot n_h\,ds
-
\int_{\Gamma_K}q^e\cdot n\,ds
=
\varepsilon_K
\int_{S_K}\nabla\cdot q^e\,dx.
\]
On the exact interface,
\[
q^e\cdot n=g_2,
\]
while
\[
\nabla\cdot q^e
=
-f^{+,e}+f^{-,e}.
\]
Therefore
\begin{equation}
r_K
=
\varepsilon_K
\int_{S_K}
\bigl(f^{-,e}-f^{+,e}\bigr)\,dx
+
\left(
\int_{\Gamma_K}g_2\,ds
-
\int_{\Gamma_{h,K}}g_2^e\,ds
\right).
\label{eq:mean_flux_residual}
\end{equation}

Since
\[
|S_K|\le Ch_K^3,
\]
the first term in \eqref{eq:mean_flux_residual} satisfies
\[
\begin{aligned}
&
\sum_{K\in\mathcal T_h^I}
\frac{1}{h_K^2}
\left|
\int_{S_K}
\bigl(f^{-,e}-f^{+,e}\bigr)\,dx
\right|^2
\\
&\qquad\le
Ch
\left(
\|f^{-,e}\|_{L^2(S_h)}^2
+
\|f^{+,e}\|_{L^2(S_h)}^2
\right),
\end{aligned}
\]
where
\[
S_h
=
\bigcup_{K\in\mathcal T_h^I}S_K.
\]
By the geometric estimates of Section~5.1, $S_h$ is contained in a
tubular neighborhood of $\Gamma$ of width $O(h^2)$. Since
$u^\sigma\in H^3(\Omega^\sigma)$,
\[
f^{\sigma,e}
=
-\nabla\cdot
\bigl(\beta^\sigma\nabla u^{\sigma,e}\bigr)
\in H^1(U_\Gamma).
\]
The standard narrow-strip estimate therefore gives
\[
\|f^{\sigma,e}\|_{L^2(S_h)}^2
\le
Ch^2
\|f^{\sigma,e}\|_{H^1(U_\Gamma)}^2
\le
Ch^2
\|u^\sigma\|_{H^3(\Omega^\sigma)}^2.
\]
Consequently,
\begin{equation}
\sum_{K\in\mathcal T_h^I}
\frac{1}{h_K^2}
\left|
\int_{S_K}
\bigl(f^{-,e}-f^{+,e}\bigr)\,dx
\right|^2
\le
Ch^3
\left(
\|u^-\|_{H^3(\Omega^-)}^2
+
\|u^+\|_{H^3(\Omega^+)}^2
\right).
\label{eq:skin_source_estimate}
\end{equation}

For the second term in \eqref{eq:mean_flux_residual}, recall that
$g_2^e=g_2\circ p$. Let $\mu_{h,K}$ denote the line-element ratio
under the closest-point map
\[
p:\Gamma_{h,K}\longrightarrow\Gamma_K.
\]
The geometric estimates of Section~5.1 imply
\[
\|\mu_{h,K}-1\|_{L^\infty(\Gamma_{h,K})}
\le
Ch_K^2.
\]
Hence
\[
\int_{\Gamma_K}g_2\,ds
-
\int_{\Gamma_{h,K}}g_2^e\,ds
=
\int_{\Gamma_{h,K}}
(g_2\circ p)(\mu_{h,K}-1)\,ds,
\]
and therefore
\begin{equation}
\sum_{K\in\mathcal T_h^I}
\frac{1}{h_K^2}
\left|
\int_{\Gamma_K}g_2\,ds
-
\int_{\Gamma_{h,K}}g_2^e\,ds
\right|^2
\le
Ch^3
\|g_2\|_{L^2(\Gamma)}^2.
\label{eq:interface_measure_estimate}
\end{equation}

Combining
\eqref{eq:mean_flux_residual}--\eqref{eq:interface_measure_estimate}
gives
\[
\sum_{K\in\mathcal T_h^I}
\frac{|r_K|^2}{h_K^2}
\le
Ch^3
\left(
\|u^-\|_{H^3(\Omega^-)}^2
+
\|u^+\|_{H^3(\Omega^+)}^2
+
\|g_2\|_{H^1(\Gamma)}^2
\right).
\]
On the other hand, Corollary~\ref{cor:interface-cell-means} gives
\[
\sum_{K\in\mathcal T_h^I}
h_K^2
|\overline v_K^-|^2
\le
C\|v_h\|_h^2.
\]
Thus
\[
\begin{aligned}
|\mathcal E_{\rm flux}^m(v_h)|
&\le
\left(
\sum_{K\in\mathcal T_h^I}
\frac{|r_K|^2}{h_K^2}
\right)^{1/2}
\left(
\sum_{K\in\mathcal T_h^I}
h_K^2|\overline v_K^-|^2
\right)^{1/2}
\\
&\le
Ch^{3/2}
\left(
\|u^-\|_{H^3(\Omega^-)}
+
\|u^+\|_{H^3(\Omega^+)}
+
\|g_2\|_{H^1(\Gamma)}
\right)
\|v_h\|_h.
\end{aligned}
\]
Combining the mean and fluctuation estimates, and using $h\le1$, we
obtain
\[
|\mathcal E_{\rm flux}(v_h)|
\le
Ch
\left(
\|u^-\|_{H^3(\Omega^-)}
+
\|u^+\|_{H^3(\Omega^+)}
+
\|g_2\|_{H^1(\Gamma)}
\right)
\|v_h\|_h.
\]

Finally, for the residual-stabilization contribution, the
Cauchy--Schwarz inequality gives
\[
\begin{aligned}
|\mathcal E_{\rm res}(v_h)|
&\le
\delta
\left(
\sum_{K\in\mathcal T_h^I}
\frac{\beta^+}{\kappa}
\|\rho_1\|_{L^2(\Gamma_{h,K})}^2
\right)^{1/2}
\\
&\qquad\times
\left(
\sum_{K\in\mathcal T_h^I}
\frac{\beta^+}{\kappa}
\|R_{\Gamma_{h,K}}(v_h)\|_{L^2(\Gamma_{h,K})}^2
\right)^{1/2}.
\end{aligned}
\]
By the definition of $|v_h|_R$,
\[
\left(
\sum_{K\in\mathcal T_h^I}
\frac{\beta^+}{\kappa}
\|R_{\Gamma_{h,K}}(v_h)\|_{L^2(\Gamma_{h,K})}^2
\right)^{1/2}
=
\delta^{-1/2}|v_h|_R.
\]
Hence
\[
|\mathcal E_{\rm res}(v_h)|
\le
\delta^{1/2}
\left(
\sum_{K\in\mathcal T_h^I}
\frac{\beta^+}{\kappa}
\|\rho_1\|_{L^2(\Gamma_{h,K})}^2
\right)^{1/2}
|v_h|_R.
\]
Using Lemma~\ref{lem:law_residual} and
$|v_h|_R\le\|v_h\|_h$, we obtain
\[
|\mathcal E_{\rm res}(v_h)|
\le
Ch
\left(
\|u^-\|_{H^2(\Omega^-)}
+
\|u^+\|_{H^2(\Omega^+)}
+
\|g_1\|_{H^1(\Gamma)}
\right)
\|v_h\|_h.
\]

Combining the estimates for
$\mathcal E_{\rm law}$,
$\mathcal E_{\rm flux}$, and
$\mathcal E_{\rm res}$, and using
\[
\|u^\pm\|_{H^2(\Omega^\pm)}
\le
C\|u^\pm\|_{H^3(\Omega^\pm)},
\]
we conclude that
\[
|\mathcal E_h(v_h)|
\le
Ch
\left(
\|u^-\|_{H^3(\Omega^-)}
+
\|u^+\|_{H^3(\Omega^+)}
+
\|g_1\|_{H^1(\Gamma)}
+
\|g_2\|_{H^1(\Gamma)}
\right)
\|v_h\|_h.
\]
This proves the proposition.
\end{proof}

\subsection{Global Approximation in the Mesh-Dependent Norm}

We next establish the global approximation estimate required in the
error analysis. The local approximation properties developed in
Section~3 control the bulk, interface-jump, and mesh-edge contributions.
The augmented flux-trace term follows from a trace estimate, while the
residual-stabilization term requires an additional narrow-strip
argument near the interface.

\begin{theorem}[Global approximation in the mesh-dependent norm]
\label{thm:global_approximation}
Assume that
\[
u^-\in H^2(\Omega^-),
\qquad
u^+\in H^3(\Omega^+),
\]
and let $u^{\sigma,e}$, $\sigma=\pm$, denote the fixed bounded
extensions introduced above. Then there exists $v_h\in V_{h,0}$ such
that
\begin{equation}
\|u^e-v_h\|_{h,*}
\le
Ch
\left(
\|u^-\|_{H^2(\Omega^-)}
+
\|u^+\|_{H^3(\Omega^+)}
\right).
\label{eq:global_approximation}
\end{equation}
The constant $C$ is independent of $h$ and of the position of the
interface relative to the background mesh. For fixed $\kappa>0$, it
may depend on $\kappa$, the diffusion coefficients, the penalty and
stabilization parameters, and the shape-regularity constant of the
mesh.
\end{theorem}

\begin{proof}
For every interface element $K\in\mathcal T_h^I$, choose affine
polynomials
\[
p_K^\sigma\in P_1(K),
\qquad \sigma=\pm,
\]
satisfying
\begin{equation}
\|u^{\sigma,e}-p_K^\sigma\|_{0,K}
+
h_K
|u^{\sigma,e}-p_K^\sigma|_{1,K}
\le
Ch_K^2
|u^{\sigma,e}|_{2,K}.
\label{eq:local_affine_approximation}
\end{equation}
Since
\[
P_1(K_h^-)\times P_1(K_h^+)
\subset V(K)
\]
for both Type I and Type II configurations, define
\[
v_h^\sigma|_{K_h^\sigma}
=
p_K^\sigma|_{K_h^\sigma},
\qquad \sigma=\pm.
\]

On non-interface elements, let $v_h$ be the standard piecewise linear
approximant, chosen to preserve the homogeneous Dirichlet boundary
condition. Since $\Gamma$ is a closed internal interface, for
sufficiently small $h$ every interface element is disjoint from
$\partial\Omega$. Hence the above local construction on interface
elements, together with the boundary-preserving approximation on
non-interface elements, defines a function
\[
v_h\in V_{h,0}.
\]

Set
\[
e_K^\sigma
=
u^{\sigma,e}-v_h^\sigma,
\qquad \sigma=\pm.
\]
By the definition of the augmented mesh-dependent norm,
\[
\|u^e-v_h\|_{h,*}^2
=
I_1+I_2+I_3+I_4+I_5,
\]
where
\[
I_1
:=
\sum_{K\in\mathcal T_h}
\sum_{\sigma=\pm}
\beta^\sigma
|e_K^\sigma|_{1,K_h^\sigma}^2,
\]
\[
I_2
:=
\sum_{K\in\mathcal T_h^I}
\frac{\beta^+}{\kappa}
\|[u^e-v_h]\|_{0,\Gamma_{h,K}}^2,
\]
\[
I_3
:=
\sum_{e\in\mathcal E_h^{\rm nc}}
\frac{\sigma}{h_e}
\int_e
\beta_e
\llbracket u^e-v_h\rrbracket_e^2\,ds,
\]
\[
I_4
:=
\sum_{e\in\mathcal E_h^{\rm nc}}
h_e
\int_e
\frac{1}{\beta_e}
\left|
\{\beta\nabla(u^e-v_h)\cdot n_e\}
\right|^2\,ds,
\]
and
\[
I_5
:=
\delta
\sum_{K\in\mathcal T_h^I}
\frac{\beta^+}{\kappa}
\|R_{\Gamma_{h,K}}(u^e-v_h)\|_{0,\Gamma_{h,K}}^2.
\]

We estimate these five terms separately.

For the broken gradient term,
\eqref{eq:local_affine_approximation} gives
\[
|e_K^\sigma|_{1,K_h^\sigma}
\le
Ch_K|u^{\sigma,e}|_{2,K}.
\]
Therefore,
\begin{equation}
I_1
\le
Ch^2
\left(
\|u^-\|_{H^2(\Omega^-)}^2
+
\|u^+\|_{H^2(\Omega^+)}^2
\right).
\label{eq:I1_estimate}
\end{equation}

For the interface-jump term, the trace inequality and
\eqref{eq:local_affine_approximation} yield
\[
\begin{aligned}
\|e_K^\sigma\|_{0,\Gamma_{h,K}}^2
&\le
C
\left(
h_K^{-1}\|e_K^\sigma\|_{0,K}^2
+
h_K|e_K^\sigma|_{1,K}^2
\right)
\\
&\le
Ch_K^3|u^{\sigma,e}|_{2,K}^2.
\end{aligned}
\]
Since
\[
[u^e-v_h]=e_K^+-e_K^-
\qquad\text{on }\Gamma_{h,K},
\]
we obtain
\begin{equation}
I_2
\le
C\frac{h^3}{\kappa}
\left(
\|u^-\|_{H^2(\Omega^-)}^2
+
\|u^+\|_{H^2(\Omega^+)}^2
\right).
\label{eq:I2_estimate}
\end{equation}

Next, let
\[
e=K_1\cap K_2\in\mathcal E_h^{\rm nc}.
\]
On each physical-side portion of $e$, the corresponding extension of
the exact solution is single-valued. Hence
\[
\llbracket u^e\rrbracket_e=0
\qquad\text{a.e. on }e,
\]
and therefore
\[
\llbracket u^e-v_h\rrbracket_e
=
-\llbracket v_h\rrbracket_e.
\]
Equivalently, on each side of $e$ the jump of $u^e-v_h$ is the
difference of the corresponding local approximation errors.

Using the trace inequality on the neighboring parent triangles,
\[
\|e_K^\sigma\|_{0,e\cap K_h^\sigma}^2
\le
C
\left(
h_K^{-1}\|e_K^\sigma\|_{0,K}^2
+
h_K|e_K^\sigma|_{1,K}^2
\right)
\le
Ch_K^3|u^{\sigma,e}|_{2,K}^2.
\]
Since $\beta_e=\beta^\sigma$ on each physical-side portion of $e$,
shape regularity and the uniformly bounded number of edges per element
give
\begin{equation}
I_3
\le
Ch^2
\left(
\|u^-\|_{H^2(\Omega^-)}^2
+
\|u^+\|_{H^2(\Omega^+)}^2
\right).
\label{eq:I3_estimate}
\end{equation}

For the augmented flux-trace term, the trace inequality applied to
$\nabla e_K^\sigma$ gives
\[
\|\partial_{n_e}e_K^\sigma\|_{0,e\cap K_h^\sigma}^2
\le
C
\left(
h_K^{-1}|e_K^\sigma|_{1,K}^2
+
h_K|e_K^\sigma|_{2,K}^2
\right).
\]
Since $v_h^\sigma$ is affine on $K_h^\sigma$,
\[
|e_K^\sigma|_{2,K}
=
|u^{\sigma,e}|_{2,K},
\]
and \eqref{eq:local_affine_approximation} therefore gives
\[
\|\partial_{n_e}e_K^\sigma\|_{0,e\cap K_h^\sigma}^2
\le
Ch_K|u^{\sigma,e}|_{2,K}^2.
\]
Using
\[
\left|
\{\beta\nabla(u^e-v_h)\cdot n_e\}
\right|^2
\le
\frac12
\sum_{i=1}^2
\left|
\beta\nabla(u^e-v_h)|_{K_i}\cdot n_e
\right|^2,
\]
together with the phasewise definition of $\beta_e$, shape regularity,
and the uniformly bounded overlap of the edge patches, we obtain
\begin{equation}
I_4
\le
Ch^2
\left(
\|u^-\|_{H^2(\Omega^-)}^2
+
\|u^+\|_{H^2(\Omega^+)}^2
\right).
\label{eq:I4_estimate}
\end{equation}

It remains to estimate the residual-stabilization term. On each
interface element,
\[
R_{\Gamma_{h,K}}(u^e-v_h)
=
[e_K]
-
\kappa\partial_{n_h}e_K^+,
\]
and hence
\[
\begin{aligned}
\|R_{\Gamma_{h,K}}(u^e-v_h)\|_{0,\Gamma_{h,K}}^2
\le{}&
2\|[e_K]\|_{0,\Gamma_{h,K}}^2
\\
&+
2\kappa^2
\|\partial_{n_h}e_K^+\|_{0,\Gamma_{h,K}}^2.
\end{aligned}
\]
The first term satisfies
\[
\|[e_K]\|_{0,\Gamma_{h,K}}^2
\le
Ch_K^3
\sum_{\sigma=\pm}
|u^{\sigma,e}|_{2,K}^2.
\]
For the second term, the trace inequality gives
\[
\|\partial_{n_h}e_K^+\|_{0,\Gamma_{h,K}}^2
\le
Ch_K|u^{+,e}|_{2,K}^2.
\]

Let
\[
U_h
=
\operatorname{int}
\left(
\bigcup_{K\in\mathcal T_h^I}K
\right).
\]
Since every interface element intersects $\Gamma$ and has diameter
bounded by $h$, there exists a constant $c>0$, independent of $h$,
such that
\[
U_h
\subset
\{x:\operatorname{dist}(x,\Gamma)<ch\}.
\]
Let $U_\delta$ be a fixed tubular neighborhood of $\Gamma$ containing
$U_h$ for sufficiently small $h$. Since
\(
u^+\in H^3(\Omega^+),
\)
its fixed bounded extension satisfies
\(
u^{+,e}\in H^3(U_\delta).
\)
Applying the narrow-strip estimate to
\(
D^2u^{+,e}\in H^1(U_\delta)
\)
gives
\begin{equation}
\sum_{K\in\mathcal T_h^I}
|u^{+,e}|_{2,K}^2
\le
Ch\|u^+\|_{H^3(\Omega^+)}^2.
\label{eq:narrow_strip_H2}
\end{equation}
Consequently,
\begin{equation}
I_5
\le
C\frac{h^3}{\kappa}
\left(
\|u^-\|_{H^2(\Omega^-)}^2
+
\|u^+\|_{H^2(\Omega^+)}^2
\right)
+
C\kappa h^2
\|u^+\|_{H^3(\Omega^+)}^2.
\label{eq:I5_estimate}
\end{equation}

Combining
\eqref{eq:I1_estimate}--\eqref{eq:I5_estimate}
and recalling that $\kappa>0$ is fixed, we obtain
\[
\|u^e-v_h\|_{h,*}^2
\le
Ch^2
\left(
\|u^-\|_{H^2(\Omega^-)}^2
+
\|u^+\|_{H^3(\Omega^+)}^2
\right).
\]
Taking square roots proves
\eqref{eq:global_approximation}.
\end{proof}

\subsection{A Priori Error Estimate}

We now combine the stability, consistency, and approximation results
to obtain the main error estimate.

\begin{theorem}[A priori error estimate]
\label{thm:apriori_error}
Assume that
\[
u^-\in H^3(\Omega^-),
\qquad
u^+\in H^3(\Omega^+),
\qquad
g_1,g_2\in H^1(\Gamma).
\]
Then the discrete solution $u_h\in V_{h,0}$ satisfies
\begin{equation}
\|u^e-u_h\|_h
\le
Ch
\left(
\|u^-\|_{H^3(\Omega^-)}
+
\|u^+\|_{H^3(\Omega^+)}
+
\|g_1\|_{H^1(\Gamma)}
+
\|g_2\|_{H^1(\Gamma)}
\right),
\label{eq:apriori_error}
\end{equation}
where $C$ is independent of $h$ and of the position of the interface
relative to the background mesh. For fixed $\kappa>0$, the constant
may depend on $\kappa$, the diffusion coefficients, the penalty and
stabilization parameters, and the shape-regularity constant of the
mesh.
\end{theorem}

\begin{proof}
Let $v_h\in V_{h,0}$ be arbitrary. By
Proposition~\ref{prop:coercivity},
\[
\|u_h-v_h\|_h
\le
C
\sup_{0\ne w_h\in V_{h,0}}
\frac{|A_h(u_h-v_h,w_h)|}{\|w_h\|_h}.
\]
Using the discrete problem and the definition
\eqref{eq:consistency_functional} of the consistency functional,
\[
\begin{aligned}
A_h(u_h-v_h,w_h)
&=
L_h(w_h)-A_h(v_h,w_h)
\\
&=
A_h(u^e,w_h)-\mathcal E_h(w_h)-A_h(v_h,w_h)
\\
&=
A_h(u^e-v_h,w_h)-\mathcal E_h(w_h).
\end{aligned}
\]
Therefore, by Proposition~\ref{prop:continuity},
\[
\|u_h-v_h\|_h
\le
C
\left(
\|u^e-v_h\|_{h,*}
+
\sup_{0\ne w_h\in V_{h,0}}
\frac{|\mathcal E_h(w_h)|}{\|w_h\|_h}
\right).
\]
The triangle inequality then gives
\[
\|u^e-u_h\|_h
\le
C
\left(
\|u^e-v_h\|_{h,*}
+
\sup_{0\ne w_h\in V_{h,0}}
\frac{|\mathcal E_h(w_h)|}{\|w_h\|_h}
\right).
\]

Choose $v_h$ as in
Theorem~\ref{thm:global_approximation}. Then
\[
\|u^e-v_h\|_{h,*}
\le
Ch
\left(
\|u^-\|_{H^2(\Omega^-)}
+
\|u^+\|_{H^3(\Omega^+)}
\right).
\]
On the other hand,
Proposition~\ref{prop:geometric_consistency} gives
\[
\sup_{0\ne w_h\in V_{h,0}}
\frac{|\mathcal E_h(w_h)|}{\|w_h\|_h}
\le
Ch
\left(
\|u^-\|_{H^3(\Omega^-)}
+
\|u^+\|_{H^3(\Omega^+)}
+
\|g_1\|_{H^1(\Gamma)}
+
\|g_2\|_{H^1(\Gamma)}
\right).
\]
Since
\[
\|u^-\|_{H^2(\Omega^-)}
\le
\|u^-\|_{H^3(\Omega^-)},
\]
combining the preceding estimates proves
\eqref{eq:apriori_error}.
\end{proof}

\section{Numerical Verification}

In this section we verify the performance of the proposed
residual-compatible immersed finite element method. The experiments
first test the exact reproduction of linear functions and then examine
the convergence behavior for manufactured solutions with continuous
and discontinuous traces. In addition to the standard solution errors,
we monitor the discrete interface residual
\[
R_{\Gamma_h}(u_h)
=
[u_h]-\kappa\partial_{n_h}u_h^+,
\]
which is represented directly by the local degrees of freedom and
incorporated into the stabilized formulation.

For Examples~1--3, the computational domain is
\[
\Omega=(0,1)^2,
\]
and the interface is the circle
\[
(x-0.5)^2+(y-0.5)^2=0.23^2.
\]
The parameters are chosen as
\[
\beta^-=10,\qquad
\beta^+=1,\qquad
\kappa=1,\qquad
\delta=1,\qquad
\sigma=20.
\]

For each example we report the \(L^2\)-error, the broken
\(H^1\)-error, and the interface residual error
\[
E_R
=
\|R_{\Gamma_h}(u_h)-g_1^e\|_{L^2(\Gamma_h)}.
\]

Graphical comparisons of the exact and numerical solutions, the pointwise
error, and the interface residual are also presented.
Although the analysis is presented for a closed internal interface, we also include
a straight interface intersecting the boundary as an additional numerical test of the
method.
\subsection{Example 1: Linear Verification Test}

Although the analysis is presented for homogeneous Dirichlet boundary
conditions, the extension to nonhomogeneous Dirichlet data is standard.
In the numerical experiments, the boundary values are prescribed from
the exact solution.

We first consider the globally linear manufactured solution
\[
u^-(x,y)=u^+(x,y)=x+y.
\]
Since the exact solution belongs locally to the discrete approximation
space, this example provides a direct verification of the local
residual-compatible construction and the global assembly.

Since
\[
\nabla u^\pm=(1,1)^T,
\qquad
\Delta u^\pm=0,
\]
the source terms are
\[
f^-=f^+=0.
\]
Moreover, $[u]=0$ on $\Gamma$, so the interface data are
\[
g_1
=
-\kappa\,\partial_nu^+,
\]
and
\[
g_2
=
(\beta^+-\beta^-)\partial_nu^+.
\]
The Dirichlet boundary data are prescribed from the exact solution.

\begin{figure}[htbp]
\centering
\includegraphics[width=0.55\textwidth]{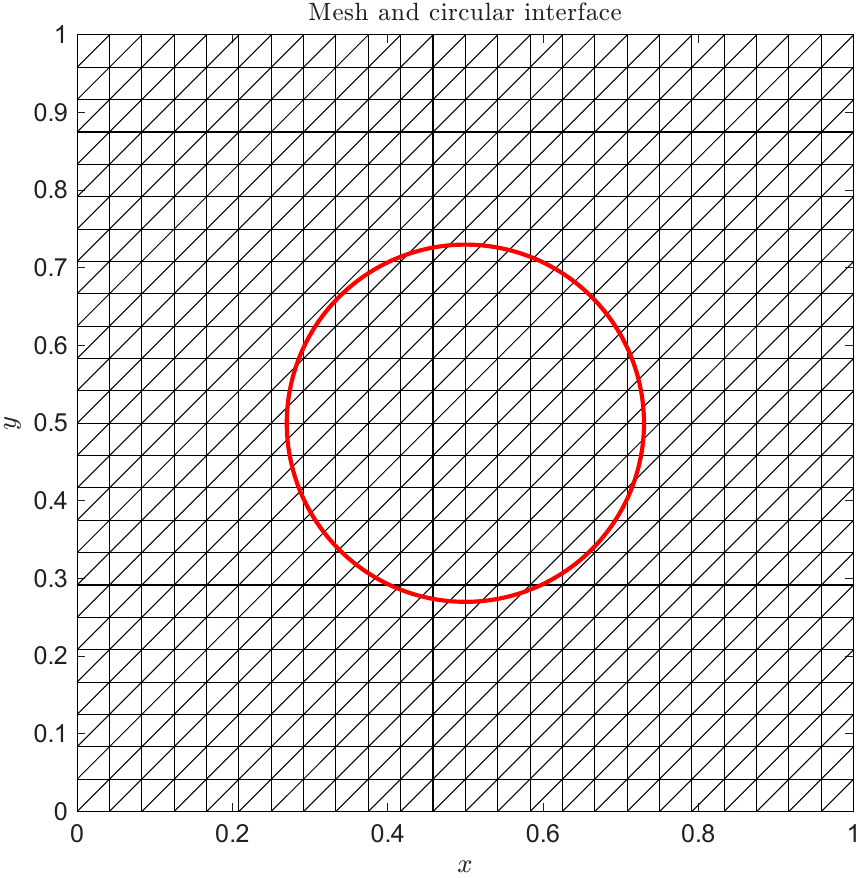}
\caption{A representative background triangulation and circular
interface used to illustrate the unfitted geometry.}
\label{fig:mesh_linear}
\end{figure}

Figure~\ref{fig:mesh_linear} shows the computational domain, the
circular interface, and a representative triangulation. The interface
cuts the background mesh without requiring body-fitted elements.

\begin{figure}[htbp]
\centering

\begin{subfigure}{0.48\textwidth}
\centering
\includegraphics[width=\linewidth]{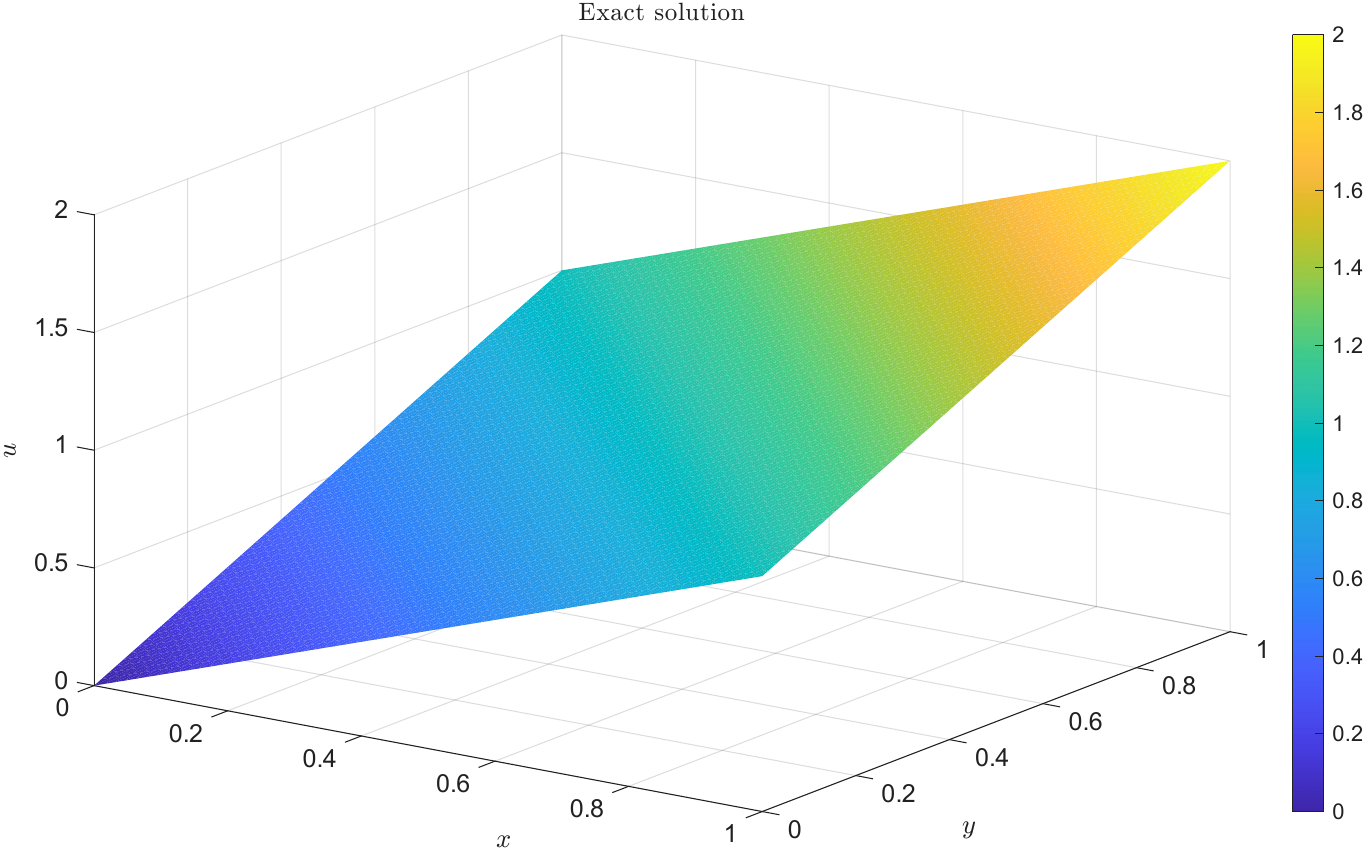}
\caption{Exact solution.}
\end{subfigure}
\hfill
\begin{subfigure}{0.48\textwidth}
\centering
\includegraphics[width=\linewidth]{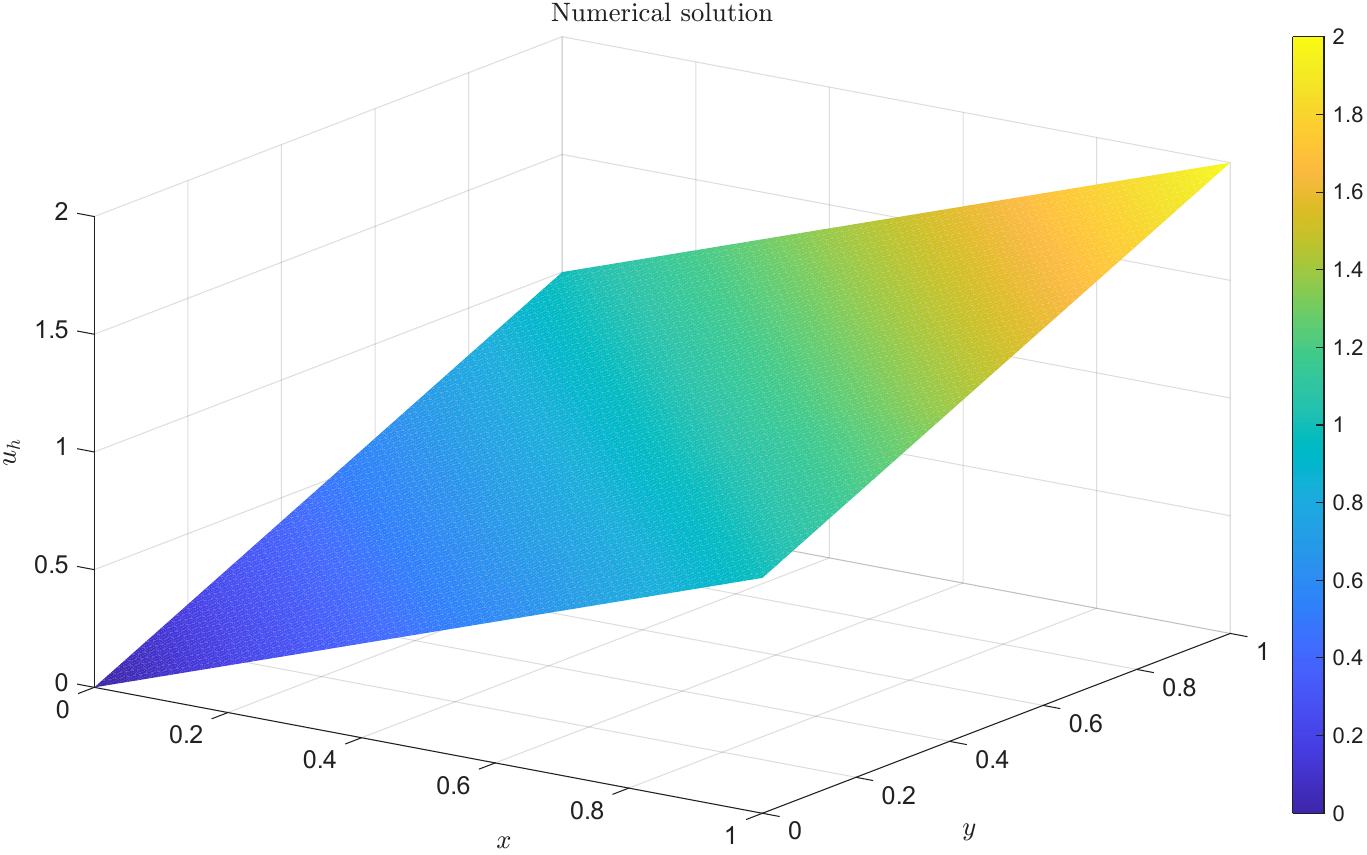}
\caption{Numerical solution.}
\end{subfigure}

\caption{Exact and numerical solutions for Example~6.1.}
\label{fig:solution_linear}

\end{figure}

\begin{figure}[htbp]
\centering

\begin{subfigure}{0.48\textwidth}
\centering
\includegraphics[width=\linewidth]{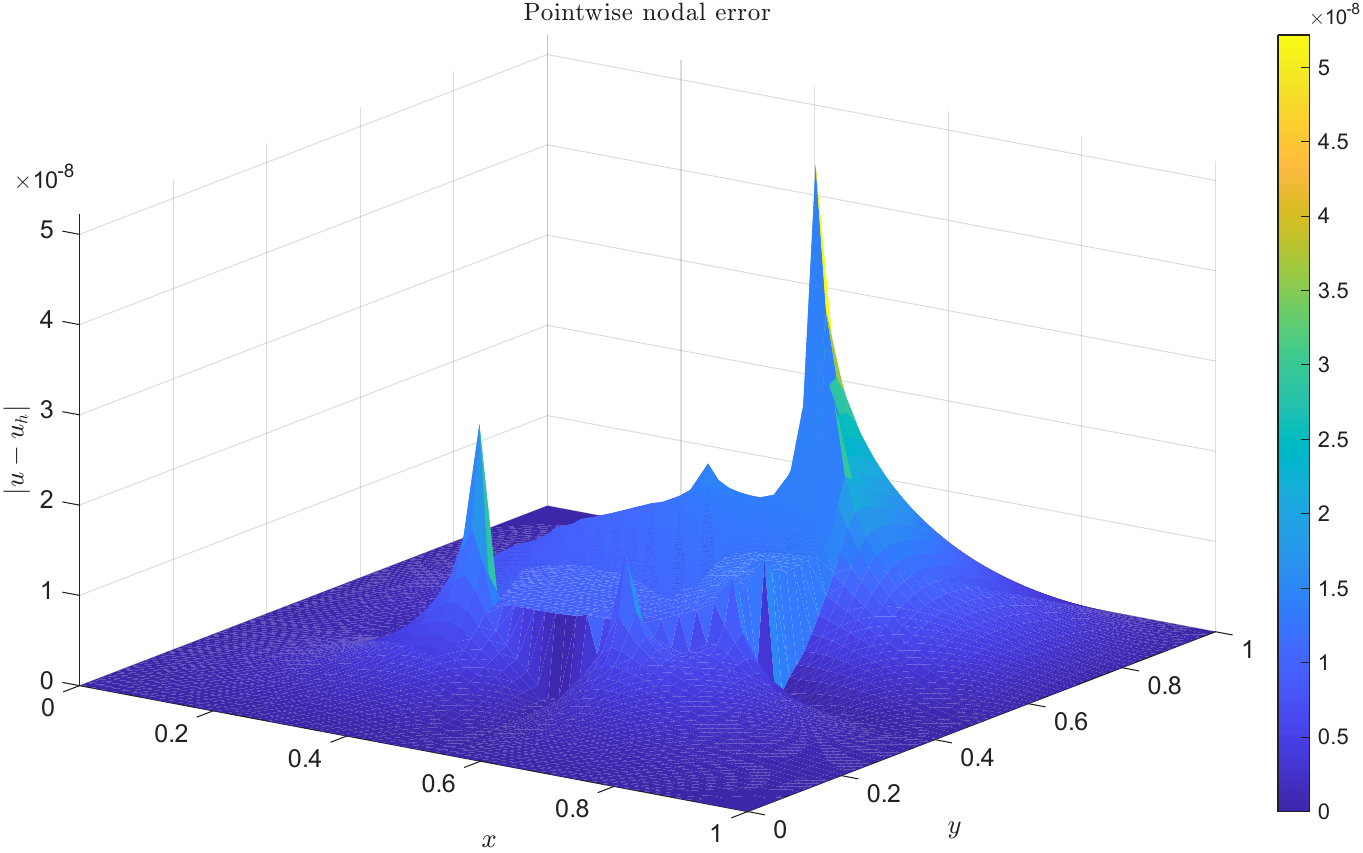}
\caption{Pointwise solution error.}
\end{subfigure}
\hfill
\begin{subfigure}{0.48\textwidth}
\centering
\includegraphics[width=\linewidth]{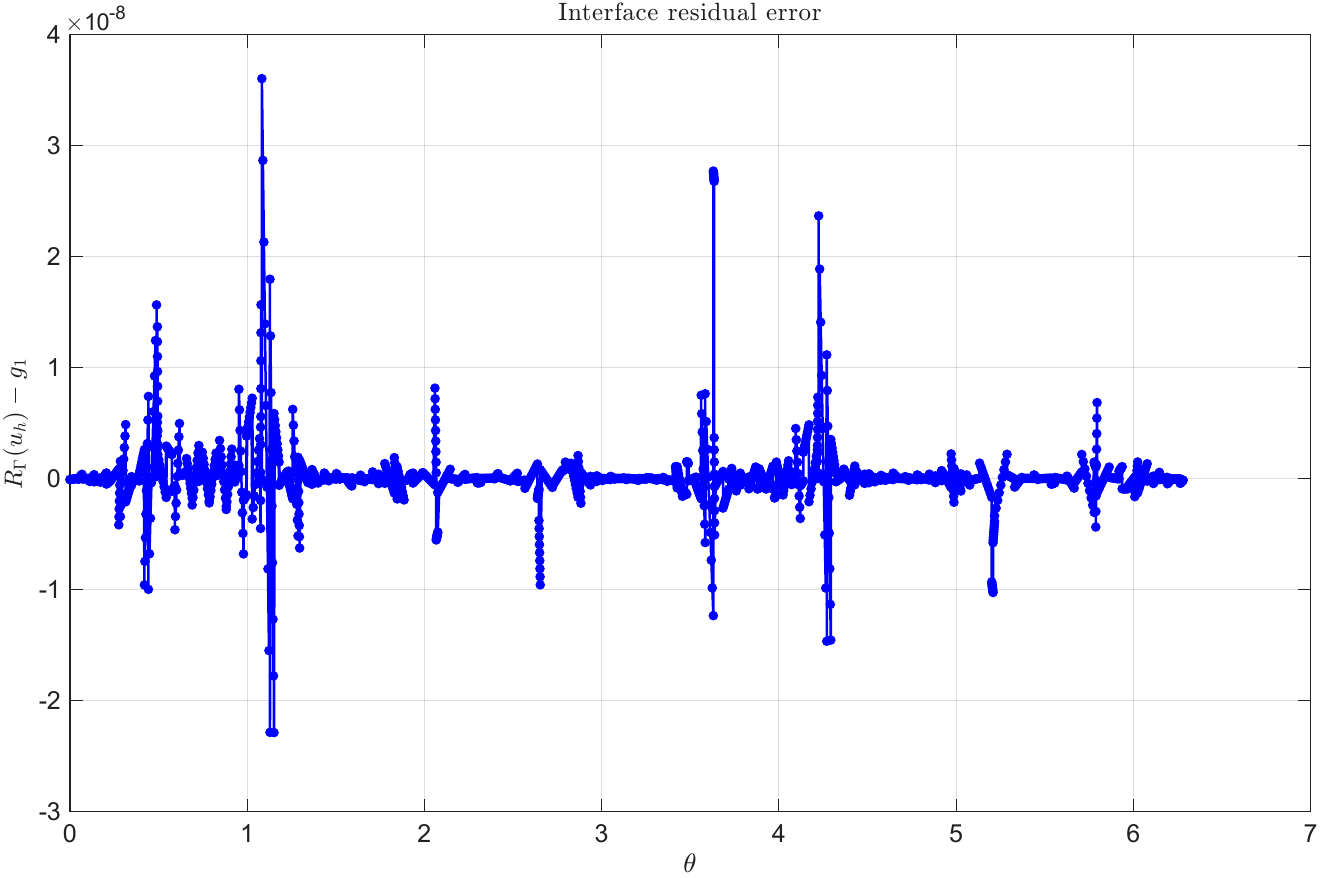}
\caption{Interface residual error.}
\end{subfigure}

\caption{Pointwise solution error (left) and interface residual error
(right) for Example~6.1.}
\label{fig:error_residual_linear}

\end{figure}

Figure~\ref{fig:solution_linear} compares the exact and numerical
solutions, while Figure~\ref{fig:error_residual_linear} presents the
pointwise solution error together with the interface residual error.

Table~\ref{tab:linear_verification} reports the numerical errors. As expected
for a solution contained in the local approximation space, the
$L^2$-error, broken $H^1$-error, and interface residual error remain
near roundoff level. These results provide a direct check of the local
residual-compatible basis functions, the interface residual degrees of
freedom, and the global assembly.

\begin{table}[htbp]
\centering
\caption{Linear verification test. The errors remain near roundoff level.}
\label{tab:linear_verification}
\begin{tabular}{c c c c c}
\hline
\(N\) & \(h\) & \(L^2\)-error & broken \(H^1\)-error & \(E_R\) \\
\hline
16 & \(6.250{\times}10^{-2}\) & \(3.504{\times}10^{-10}\) & \(1.351{\times}10^{-9}\) & \(6.916{\times}10^{-11}\) \\
32 & \(3.125{\times}10^{-2}\) & \(1.094{\times}10^{-9}\) & \(7.440{\times}10^{-9}\) & \(2.338{\times}10^{-10}\) \\
64 & \(1.562{\times}10^{-2}\) & \(6.556{\times}10^{-9}\) & \(6.386{\times}10^{-8}\) & \(3.185{\times}10^{-9}\) \\
\hline
\end{tabular}
\end{table}

\subsection{Example 2: Convergence Test}

We next consider a manufactured interface problem for which the exact
solution does not belong to the local approximation space. The purpose of this example
is to examine the convergence behavior of
the method and its consistency with the analysis in Section 5.

The exact solution is chosen as
\[
u^-(x,y)=x+y,
\]
and
\[
u^+(x,y)=x+y+\phi(x,y)^2,
\]
where
\[
\phi(x,y)
=
\sqrt{(x-0.5)^2+(y-0.5)^2}-0.23
\]
is the signed distance function to the circular interface. Since
$\phi=0$ on $\Gamma$, the exact solution has a continuous trace across
the interface,
\[
[u]=0
\qquad\text{on }\Gamma.
\]
The corresponding source term, interface data, and boundary values are
obtained directly from the governing equations and the exact solution.

\begin{figure}[htbp]
\centering

%

\includegraphics[width=.48\textwidth]{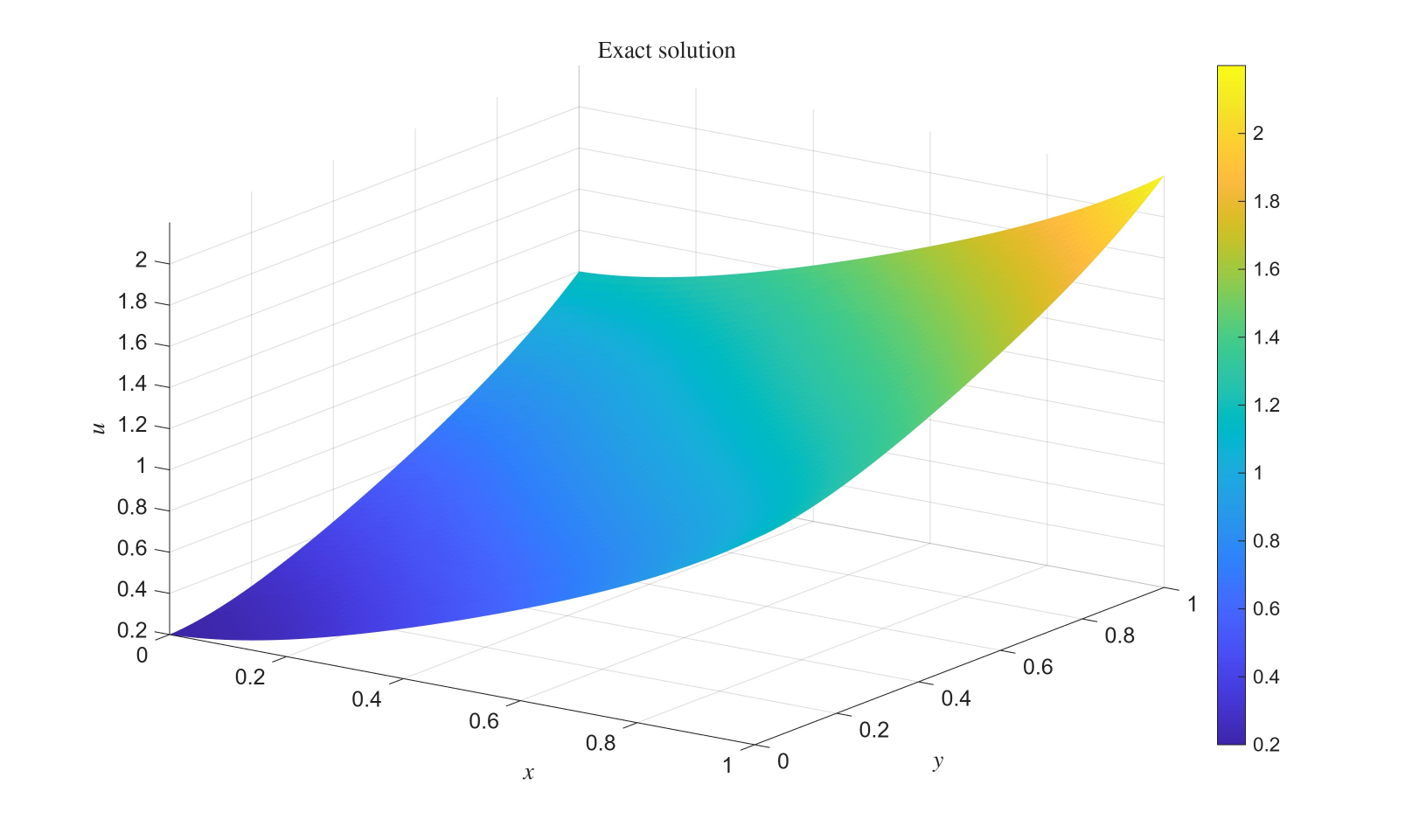}
\hfill
\includegraphics[width=.48\textwidth]{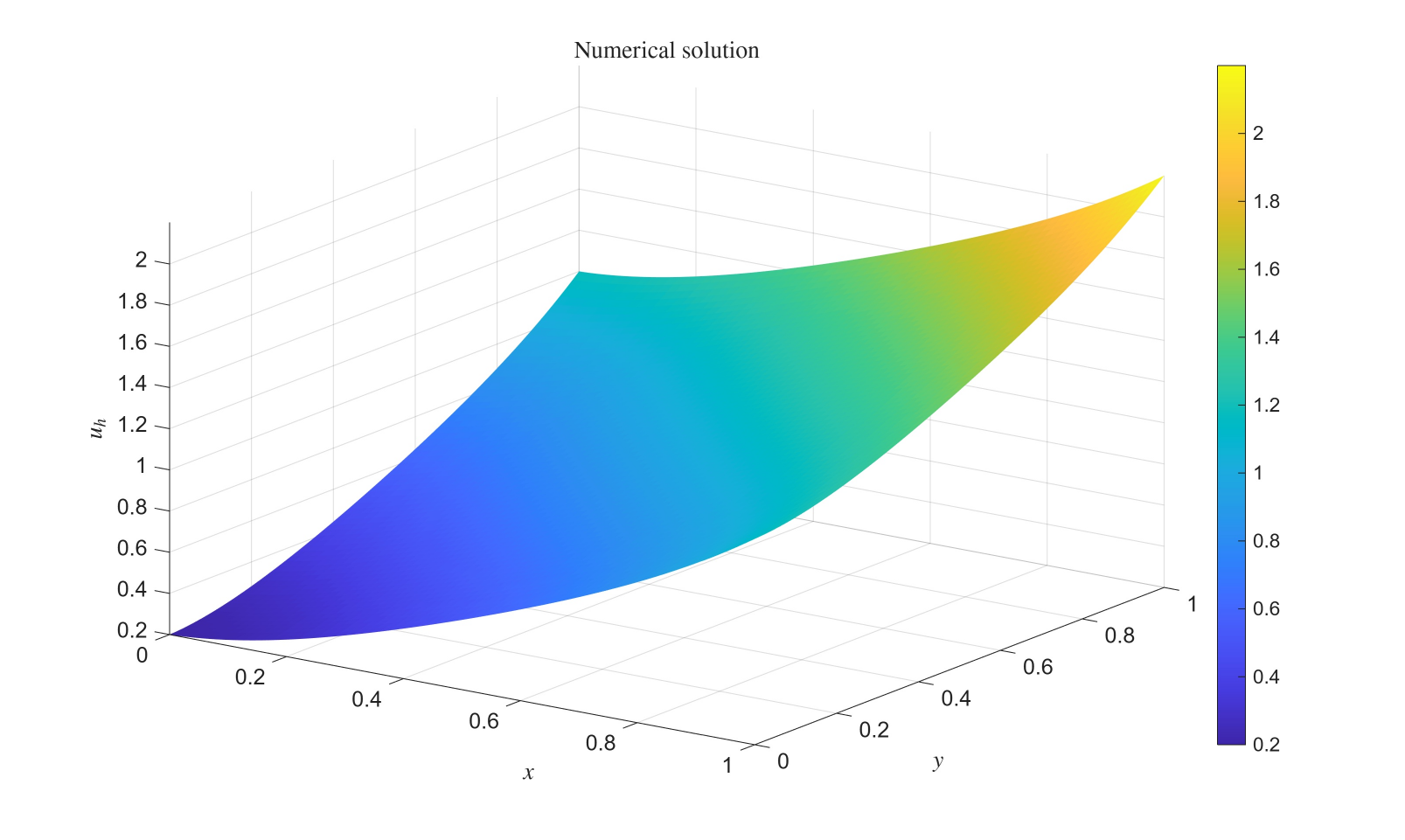}

\caption{Exact solution (left) and numerical solution (right) for
Example~6.2.}

\label{fig:example2_solution}

\end{figure}

Figure~\ref{fig:example2_solution} compares the exact and numerical
solutions on the finest mesh. The numerical approximation captures the
solution accurately across the unfitted interface without visible
oscillations.

\begin{figure}[htbp]

\centering

%

\includegraphics[width=.48\textwidth]{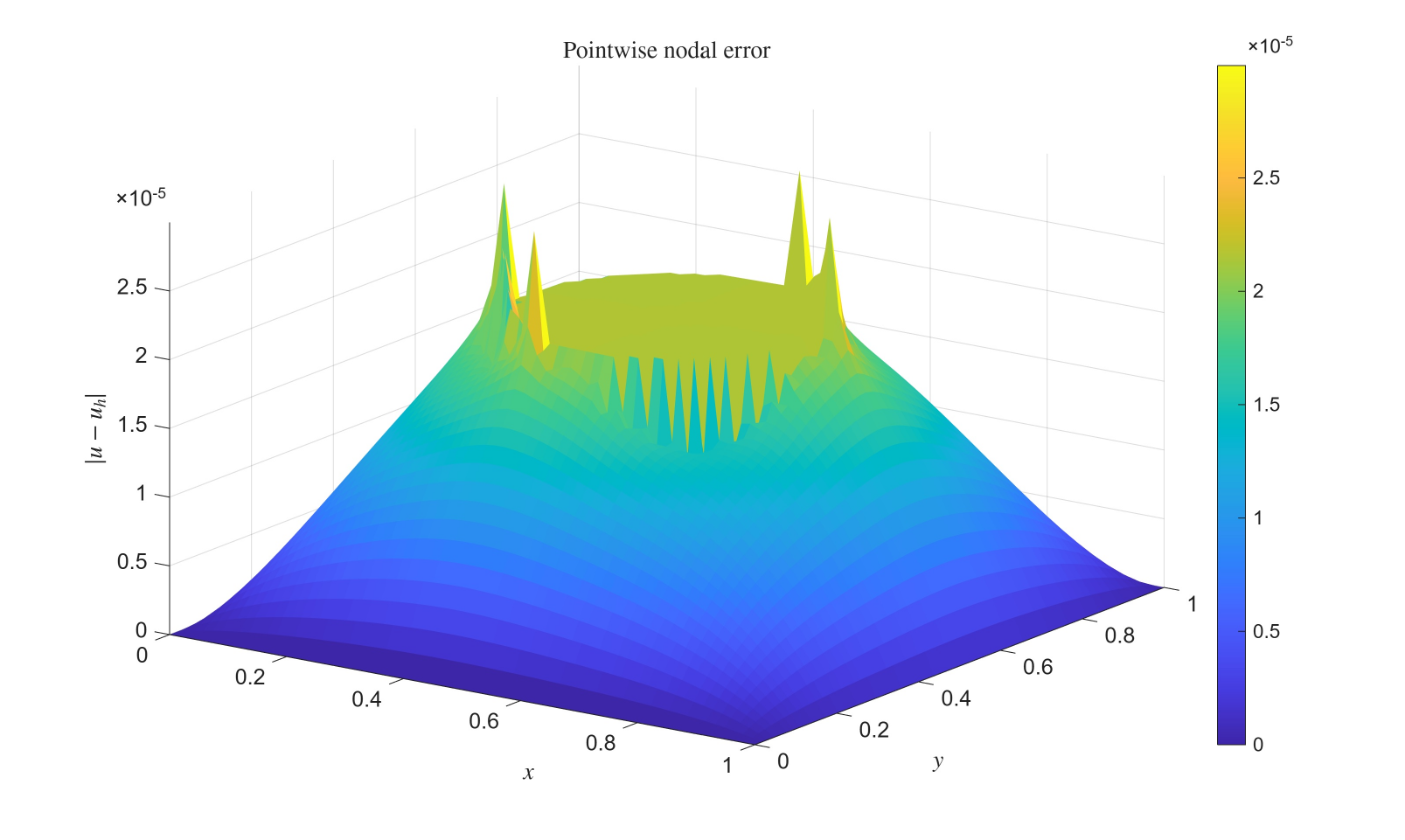}
\hfill
\includegraphics[width=.48\textwidth]{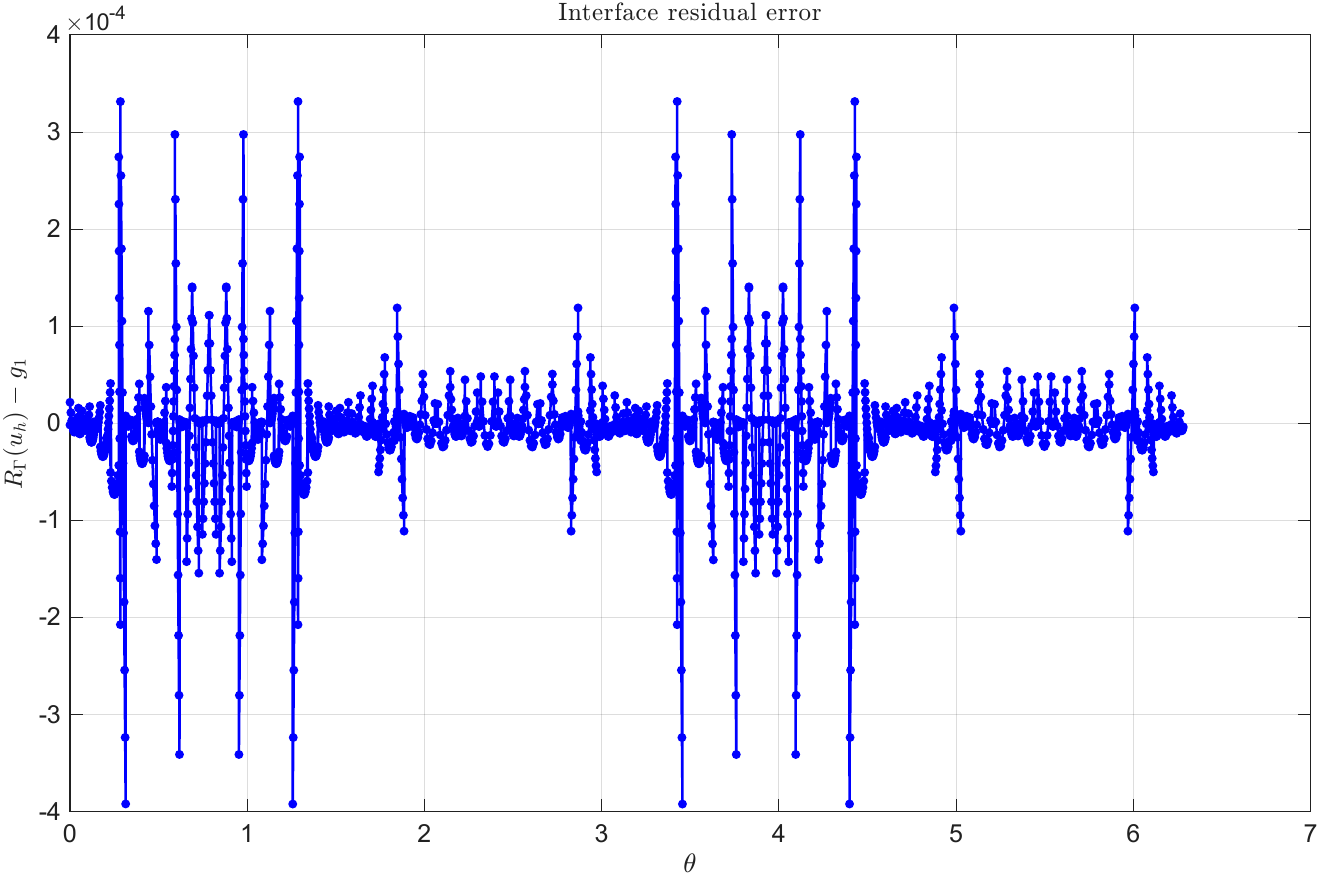}

\caption{Pointwise solution error (left) and interface residual error
(right) for Example~6.2.}

\label{fig:example2_error}

\end{figure}

Figure~\ref{fig:example2_error} shows the pointwise solution error and
the interface residual error. The solution error is distributed
smoothly over the computational domain, while the interface residual
remains small along the interface.

Table~\ref{tab:example2} reports the numerical errors and
the observed convergence rates. The results exhibit second-order
convergence in the $L^2$-norm and first-order convergence in the broken
$H^1$-norm. The observed first-order rate in the broken $H^1$-norm is
consistent with the first-order mesh-dependent energy-norm estimate
established in Section~5. The interface residual error also decreases
rapidly under mesh refinement, with an observed rate approaching second
order on the meshes tested.

\begin{table}[htbp]
\centering
\small
\setlength{\tabcolsep}{4pt}

\caption{Convergence history for Example~6.2.}
\label{tab:example2}
\begin{tabular}{c c c c c c c c}
\hline
$N$ & $h$
& $L^2$ & order
& $H^1_h$ & order
& $E_R$ & order\\
\hline
16 & \(6.250{\times}10^{-2}\) &
\(9.428{\times}10^{-4}\) & -- &
\(4.419{\times}10^{-2}\) & -- &
\(6.797{\times}10^{-4}\) & -- \\
32 & \(3.125{\times}10^{-2}\) &
\(2.364{\times}10^{-4}\) & \(1.996\) &
\(2.218{\times}10^{-2}\) & \(0.995\) &
\(2.271{\times}10^{-4}\) & \(1.582\) \\
64 & \(1.562{\times}10^{-2}\) &
\(5.910{\times}10^{-5}\) & \(2.000\) &
\(1.110{\times}10^{-2}\) & \(0.999\) &
\(6.183{\times}10^{-5}\) & \(1.877\) \\
\hline
\end{tabular}
\end{table}
\subsection{Example 3: Discontinuous Trace Test}

We finally consider a manufactured problem with a nonzero solution
jump across the interface. This example tests the method when the
interface residual contains both a discontinuous trace and a one-sided
normal derivative.

The exact solution is chosen as
\[
u^-(x,y)=x+y,
\]
and
\[
u^+(x,y)=x+y+\alpha+\phi(x,y)^2,
\]
where
\[
\phi(x,y)
=
(x-0.5)^2+(y-0.5)^2-r^2,
\qquad
r=0.23,
\qquad
\alpha=0.5.
\]

Note that \(\phi=0\) on \(\Gamma\), and the exact solution is constructed
so that
\[
[u]=\alpha
\qquad\text{on }\Gamma.
\]
Consequently, the interface residual
\[
R_\Gamma(u)=[u]-\kappa\partial_n u^+
\]
now contains the nonzero trace-jump contribution $[u]=\alpha$. The
interface datum \(g_1\) is obtained by evaluating the above residual
with the manufactured exact solution. Thus the exact solution satisfies
the residual interface condition
\[
R_\Gamma(u)=g_1
\qquad\text{on }\Gamma,
\]
while possessing the prescribed nonzero trace jump.

The corresponding source term, boundary condition, and interface data are
again obtained directly from the governing equations and the exact
solution.

\begin{figure}[htbp]
\centering

\begin{subfigure}{0.48\textwidth}
\centering
\includegraphics[width=\linewidth]{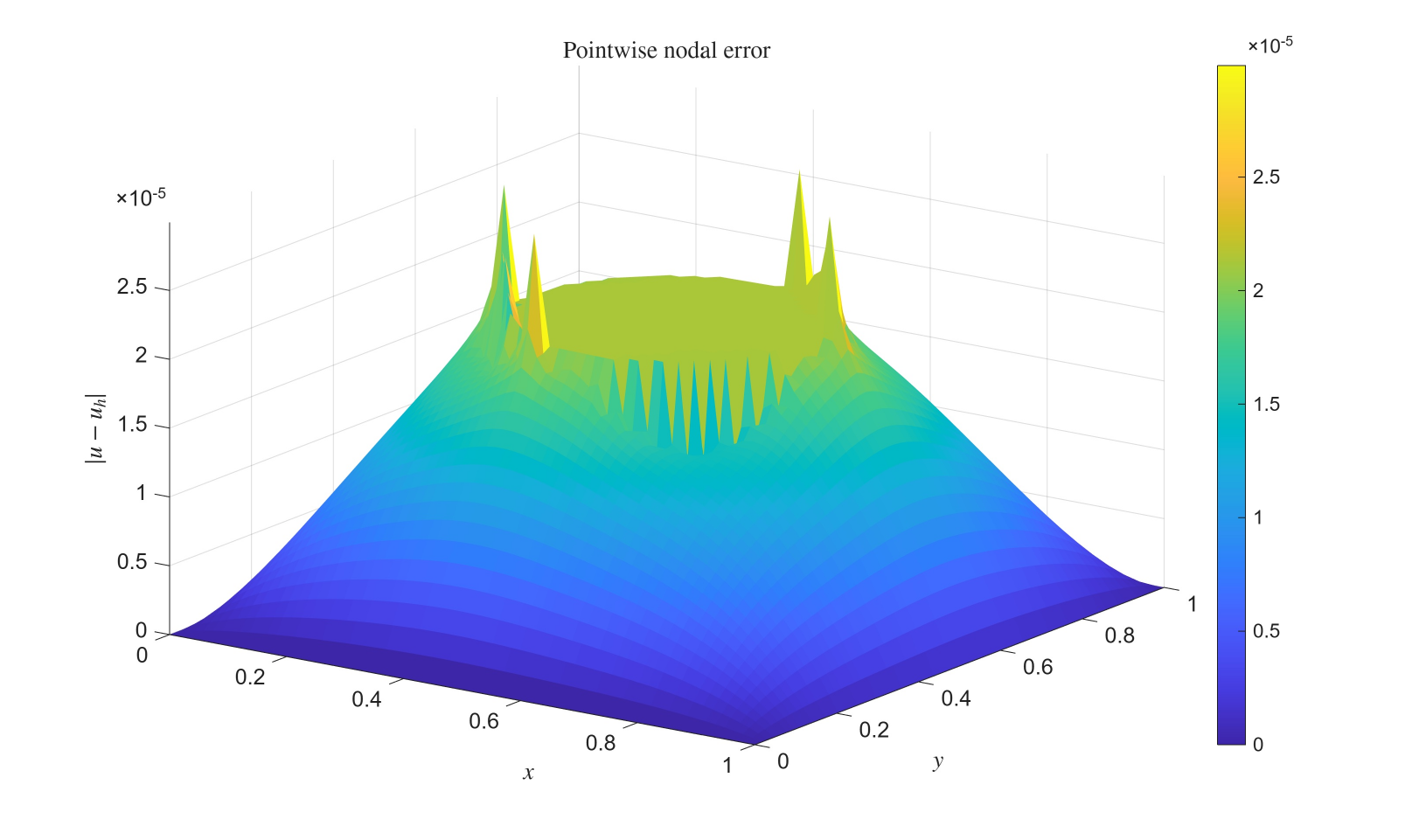}
\caption{Pointwise solution error.}
\label{fig:error_ex3}
\end{subfigure}
\hfill
\begin{subfigure}{0.48\textwidth}
\centering
\includegraphics[width=\linewidth]{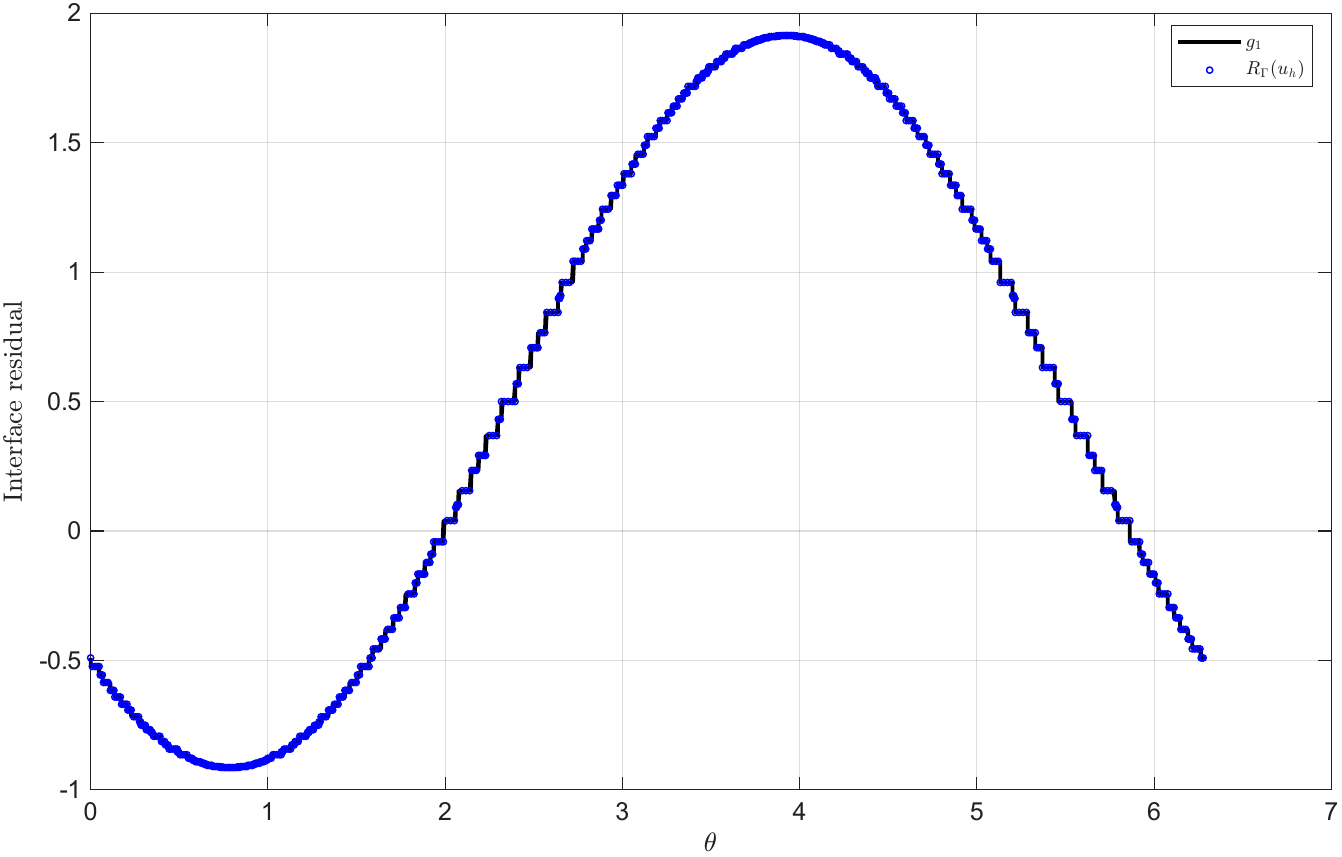}
\caption{Exact and computed interface residuals.}
\label{fig:residual_ex3}
\end{subfigure}

\caption{Example~6.3. Pointwise solution error (left) and comparison of
the prescribed interface datum $g_1^e$ with the computed interface residual
$R_{\Gamma_h}(u_h)$ (right).}
\label{fig:error_residual_ex3}
\end{figure}

The left panel of Figure~\ref{fig:error_residual_ex3} shows the
pointwise solution error, while the right panel compares the extended interface datum $g_1^e$
with the computed residual $R_{\Gamma_h}(u_h)$.
The two curves are nearly indistinguishable, illustrating the accurate
representation of the residual interface condition.

\renewcommand{\thesubfigure}{\alph{subfigure}}
\setcounter{subfigure}{0}

Table~\ref{tab:example3} reports the convergence history.The results show that
the method retains essentially the same
convergence behavior as in Example 6.2, even in the presence of a
nonzero solution jump.

\begin{table}[htbp]
\centering
\small
\setlength{\tabcolsep}{3.5pt}
\caption{Convergence history for Example~6.3.}
\label{tab:example3}
\begin{tabular}{c c c c c c c c}
\hline
\(N\) & \(h\) &
\(L^2\) & rate &
\(H^1_h\) & rate &
\(E_R\) & rate \\
\hline
16 & \(6.250{\times}10^{-2}\) &
\(9.428{\times}10^{-4}\) & -- &
\(4.419{\times}10^{-2}\) & -- &
\(6.796{\times}10^{-4}\) & -- \\
32 & \(3.125{\times}10^{-2}\) &
\(2.364{\times}10^{-4}\) & \(1.996\) &
\(2.218{\times}10^{-2}\) & \(0.995\) &
\(2.271{\times}10^{-4}\) & \(1.581\) \\
64 & \(1.562{\times}10^{-2}\) &
\(5.910{\times}10^{-5}\) & \(2.000\) &
\(1.110{\times}10^{-2}\) & \(0.999\) &
\(6.182{\times}10^{-5}\) & \(1.877\) \\
\hline
\end{tabular}
\end{table}

The convergence rates are essentially the same as in Example~6.2.
Thus the nonzero trace jump does not degrade the observed accuracy of
the method.

To examine the effect of a larger coefficient contrast within the
closed-interface setting considered in the analysis, we repeat the same
experiment with
\[
\beta^-=100,
\qquad
\beta^+=1,
\]
while leaving the remaining parameters and the manufactured solution
unchanged. The results are reported in Table~\ref{tab:example3_contrast}.

\begin{table}[htbp]
\centering
\small
\setlength{\tabcolsep}{3.5pt}
\caption{Example~6.3 with the larger coefficient contrast
$\beta^-/\beta^+=100$.}
\label{tab:example3_contrast}
\begin{tabular}{c c c c c c c c}
\hline
\(N\) & \(h\) &
\(L^2\) & rate &
\(H^1_h\) & rate &
\(E_R\) & rate \\
\hline
16 & \(6.250{\times}10^{-2}\) &
\(9.419{\times}10^{-4}\) & -- &
\(4.419{\times}10^{-2}\) & -- &
\(6.797{\times}10^{-4}\) & -- \\
32 & \(3.125{\times}10^{-2}\) &
\(2.362{\times}10^{-4}\) & \(1.996\) &
\(2.218{\times}10^{-2}\) & \(0.995\) &
\(2.271{\times}10^{-4}\) & \(1.582\) \\
64 & \(1.562{\times}10^{-2}\) &
\(6.410{\times}10^{-5}\) & \(1.881\) &
\(1.110{\times}10^{-2}\) & \(0.999\) &
\(6.213{\times}10^{-5}\) & \(1.870\) \\
\hline
\end{tabular}
\end{table}

The first-order convergence in the broken \(H^1\) norm is essentially
unchanged, while the \(L^2\) and interface-residual errors continue to
show higher-order decay. These results indicate that the observed
accuracy is maintained for this larger fixed coefficient contrast.
The present analysis, however, is for fixed positive coefficients and
does not assert estimates that are uniform with respect to
\(\beta^-/\beta^+\).
\subsection{Example 4: A Boundary-Intersecting Straight Interface}

The preceding examples use a closed interface, in accordance with the
geometric assumptions of the analysis.  We conclude with an additional
test in which the interface intersects the boundary of the computational
domain.  This example is not covered by the theory developed above and
is included only to examine the numerical behavior of the method in
this configuration.

Let
\[
\Gamma=\{(x,y)\in\Omega:x=0.47\},
\]
so that
\[
\Omega^-=\{(x,y)\in\Omega:x<0.47\},
\qquad
\Omega^+=\{(x,y)\in\Omega:x>0.47\}.
\]
Thus $\Gamma$ is a straight interface joining the lower and upper
boundaries of $\Omega$.  In particular, the discrete interface coincides
with the exact interface, so that
\[
\Gamma_h=\Gamma,
\qquad
n_h=n=(1,0)^T.
\]

We take the manufactured solution
\[
u^-(x,y)=x+y,
\qquad
u^+(x,y)=x+y+(x-0.47)^2.
\]
The source terms and interface data are obtained from the exact solution
using the same interface conditions as in the preceding examples.
The parameters are again
\[
\beta^-=10,\qquad
\beta^+=1,\qquad
\kappa=1,\qquad
\delta=1,\qquad
\sigma=20.
\]

The penalty parameter $\sigma$ is chosen consistently with the
coercivity requirement of Proposition~\ref{prop:coercivity}, while
$\delta=1$ is used as a fixed residual-stabilization weight throughout.
The present analysis treats $\kappa>0$ as fixed; robustness in the
singular limits $\kappa\to0$ or $\kappa\to\infty$ is not addressed here.

Since the interface now meets $\partial\Omega$, the two terminal
interface elements require additional treatment of the Dirichlet
condition.  On these elements the prescribed boundary trace is imposed
directly as linear constraints on the local reconstructed functions.
This modification is confined to the two interface endpoints; the
interior local reconstruction and the global DG formulation remain
unchanged.

Table~\ref{tab:straight-interface} reports the errors under uniform mesh
refinement.  The $L^2$ error approaches second-order convergence, while
the broken $H^1$ error approaches first-order convergence.  Thus
the same bulk convergence behavior observed in the preceding
examples is retained even though the interface intersects the boundary.
The interface residual also converges, but at
a slower rate.  Additional diagnostics show that this residual error is
strongly localized in the two terminal interface elements.

\begin{table}[t]
\centering
\caption{Errors and convergence rates for the boundary-intersecting
straight-interface test.}
\label{tab:straight-interface}
\begin{tabular}{c|cc|cc|cc}
\hline
$N$
& $E_{L^2}$ & rate
& $E_{H^1}$ & rate
& $E_R$ & rate\\
\hline
16
& $5.058\times10^{-4}$ & --
& $2.586\times10^{-2}$ & --
& $7.869\times10^{-3}$ & --\\
32
& $1.537\times10^{-4}$ & 1.719
& $1.381\times10^{-2}$ & 0.906
& $7.802\times10^{-3}$ & 0.012\\
64
& $3.502\times10^{-5}$ & 2.134
& $6.711\times10^{-3}$ & 1.041
& $2.587\times10^{-3}$ & 1.592\\
128
& $8.526\times10^{-6}$ & 2.038
& $3.307\times10^{-3}$ & 1.021
& $7.992\times10^{-4}$ & 1.695\\
\hline
\end{tabular}
\end{table}

Although this configuration lies outside the closed-interface setting
used in the analysis, the experiment indicates that the residual-compatible
construction remains effective when the interface meets the domain
boundary, provided that the boundary traces on the terminal interface
elements are treated appropriately.  A theoretical treatment of such
boundary-intersecting interfaces is beyond the scope of the present work.

\section{Concluding Remarks}

We have developed a residual-compatible immersed discontinuous Galerkin
method for elliptic problems with imperfect interface conditions. The
central idea is to incorporate the interface residual
\(
[u]-\kappa\partial_nu^+
\)
directly into the local degrees of freedom, rather than enforcing the
interface conditions separately in the construction of the local
approximation space. The resulting local reconstruction is then coupled
globally through a symmetric interior-penalty formulation together with
a stabilization term associated with the interface residual.

The resulting lowest-order element uses two-sided polynomial
approximations together with trace, residual, and flux degrees of
freedom. We established unisolvency, uniform algebraic stability of the
local reconstruction, and the corresponding local approximation
properties. The global formulation combines the broken diffusion form
with symmetric interior-penalty coupling and residual stabilization.
Continuity and coercivity of the discrete formulation, geometric
consistency of the polygonal interface approximation, and a first-order
a priori error estimate in the mesh-dependent energy norm were
established.

The numerical experiments exhibit first-order convergence in the broken
$H^1$-norm and approximately second-order convergence in the $L^2$-norm
in the closed-interface tests, together with accurate approximation of the
interface residual for both continuous and discontinuous solution traces.

The residual-compatible construction is not tied to the lowest-order
case considered here. It suggests a possible way to design immersed
finite element spaces from the residual operators associated with the
interface laws themselves. Higher-order constructions and extensions to
more general interface conditions provide natural directions for
further study.

Extensions to three-dimensional, vector-valued, and nonlinear
interface problems would require problem-dependent local
reconstructions and are left for future work.
 \appendix
\section{Discrete Poincar\'e Inequality}
\label{sec:discrete-poincare}

We establish a discrete Poincar\'e inequality by reducing the problem
to a weighted graph inequality.  The vertices of the graph are the
polygonal pieces of the discrete partition.  Two such vertices are
connected if the corresponding pieces are adjacent across an interior
background mesh edge or across a discrete interface segment.

Let $\mathcal P_h$ denote the collection of all nonempty polygonal
pieces.  For each interior background mesh edge
$e\in\mathcal E_h^\circ$, let
\[
\mathcal A_e
:=
\left\{
a=P\cap Q\subset e:
P,Q\in\mathcal P_h,\ |a|>0
\right\}.
\]
Thus $\mathcal A_e$ consists of the nonempty portions of $e$ shared
by polygonal pieces lying in neighboring background elements.

For a graph function
\[
m=\{m_P\}_{P\in\mathcal P_h},
\]
we associate the boundary value $m_0=0$.  Define
\begin{align}
\mathcal E_{\mathcal G}(m)
:={}&
\sum_{e\in\mathcal E_h^\circ}
\sum_{a\in\mathcal A_e}
\frac{|a|}{h_e}(m_P-m_Q)^2
\nonumber\\
&+
\sum_{K\in\mathcal T_h^I}
|\Gamma_{h,K}|
(m_{K_h^+}-m_{K_h^-})^2
\nonumber\\
&+
\sum_{P\sim\partial\Omega}
\frac{|P\cap\partial\Omega|}{h_K}m_P^2 ,
\label{eq:graph-energy}
\end{align}
where, in the last sum, $P\sim\partial\Omega$ means that
$|P\cap\partial\Omega|>0$, and $K$ denotes the background element
containing $P$.

We first relate the graph energy to the discrete seminorms.

\begin{lemma}[Control of the graph energy]
\label{lem:graph-energy-control}
Let $v_h\in V_{h,0}$, and for each $P\in\mathcal P_h$ define
\[
m_P:=\frac{1}{|P|}\int_P v_h\,dx.
\]
Then
\begin{equation}
\label{eq:local-graph-control}
\mathcal E_{\mathcal G}(m)
\le
C\left(
|v_h|_B^2+|v_h|_E^2+|v_h|_I^2
\right),
\end{equation}
where $C$ is independent of $h$ and of the position of the interface
relative to the background mesh.
\end{lemma}

\begin{proof}
We estimate separately the three contributions in
\eqref{eq:graph-energy}.

Let $a=P\cap Q\subset e$ be a nonempty portion of an interior
background mesh edge.  Define
\[
\overline v_{P,a}
:=
\frac{1}{|a|}\int_a v_h|_P\,ds,
\qquad
\overline v_{Q,a}
:=
\frac{1}{|a|}\int_a v_h|_Q\,ds.
\]
Since $v_h|_P$ is a polynomial of uniformly bounded degree and the
polygonal pieces are uniformly shape regular by
Assumption~2.1(1),(4)--(5), the polynomial inverse inequality and the local
Poincar\'e inequality give
\[
\begin{aligned}
|m_P-\overline v_{P,a}|
&\le \|v_h-m_P\|_{L^\infty(P)} \\
&\le C h_P^{-1}\|v_h-m_P\|_{0,P} \\
&\le C|v_h|_{1,P}.
\end{aligned}
\]
The same argument on $Q$ gives
\[
|m_Q-\overline v_{Q,a}|
\le C|v_h|_{1,Q}.
\]
Hence
\begin{equation}
\label{eq:mean-trace-edge}
|m_P-\overline v_{P,a}|^2
\le C|v_h|_{1,P}^2,
\qquad
|m_Q-\overline v_{Q,a}|^2
\le C|v_h|_{1,Q}^2.
\end{equation}
Importantly, the constant in \eqref{eq:mean-trace-edge} is independent
of the length of $a$: the average over $a$ is bounded by the
$L^\infty$ norm before any trace estimate is used.

Suppose first that $e\in\mathcal E_h^{\rm nc}$.  Since
\[
m_P-m_Q
=
(m_P-\overline v_{P,a})
+
(\overline v_{P,a}-\overline v_{Q,a})
+
(\overline v_{Q,a}-m_Q),
\]
and
\[
|\overline v_{P,a}-\overline v_{Q,a}|^2
\le
\frac{1}{|a|}
\int_a\llbracket v_h\rrbracket_e^2\,ds,
\]
we obtain, using $|a|\le h_e$,
\begin{equation}
\label{eq:nonconforming-mean-control}
\frac{|a|}{h_e}(m_P-m_Q)^2
\le
C\left(
|v_h|_{1,P}^2+|v_h|_{1,Q}^2
\right)
+
\frac{C}{h_e}
\int_a\llbracket v_h\rrbracket_e^2\,ds.
\end{equation}

If
\(
e\in\mathcal E_h^\circ\setminus\mathcal E_h^{\rm nc},
\)
then both neighboring elements are non-interface elements.  In this
case $a=e$ and $v_h$ is continuous across $e$, so that
\(
\overline v_{P,e}=\overline v_{Q,e}.
\)
Hence \eqref{eq:mean-trace-edge} gives
\begin{equation}
\label{eq:conforming-mean-control}
\frac{|e|}{h_e}(m_P-m_Q)^2
\le
C\left(
|v_h|_{1,P}^2+|v_h|_{1,Q}^2
\right).
\end{equation}

Since every background element has only a uniformly bounded number
of neighbors, summing
\eqref{eq:nonconforming-mean-control} and
\eqref{eq:conforming-mean-control} over the interior mesh edges gives
\begin{equation}
\label{eq:graph-edge-control}
\sum_{e\in\mathcal E_h^\circ}
\sum_{a\in\mathcal A_e}
\frac{|a|}{h_e}(m_P-m_Q)^2
\le
C\left(
|v_h|_B^2+|v_h|_E^2
\right).
\end{equation}

We next consider an interface element $K\in\mathcal T_h^I$.  Define
\[
\overline v_K^\pm
:=
\frac{1}{|\Gamma_{h,K}|}
\int_{\Gamma_{h,K}}v_h^\pm\,ds.
\]
As above, the polynomial inverse inequality followed by the local
Poincar\'e inequality gives
\begin{equation}
\label{eq:mean-trace-interface}
|m_{K_h^\pm}-\overline v_K^\pm|^2
\le
C|v_h^\pm|_{1,K_h^\pm}^2.
\end{equation}
Moreover,
\[
|\overline v_K^+-\overline v_K^-|^2
=
\left|
\frac{1}{|\Gamma_{h,K}|}
\int_{\Gamma_{h,K}}[v_h]\,ds
\right|^2
\le
\frac{1}{|\Gamma_{h,K}|}
\int_{\Gamma_{h,K}}[v_h]^2\,ds.
\]
Consequently,
\[
\begin{aligned}
|\Gamma_{h,K}|
(m_{K_h^+}-m_{K_h^-})^2
\le{}&
C|\Gamma_{h,K}|
\left(
|v_h^+|_{1,K_h^+}^2
+
|v_h^-|_{1,K_h^-}^2
\right)
\\
&+
C\int_{\Gamma_{h,K}}[v_h]^2\,ds .
\end{aligned}
\]
Since $|\Gamma_{h,K}|\le Ch_K$, summation over the interface elements
gives
\begin{equation}
\label{eq:graph-interface-control}
\sum_{K\in\mathcal T_h^I}
|\Gamma_{h,K}|
(m_{K_h^+}-m_{K_h^-})^2
\le
C\left(
|v_h|_B^2+|v_h|_I^2
\right).
\end{equation}
Here and below the generic constant may depend on the fixed positive
parameters $\beta^\pm$, $\kappa$, and $\sigma$, but not on $h$ or on
the cut position.

Finally, since $\Gamma$ is a closed internal interface, for
sufficiently small $h$ every element meeting $\partial\Omega$ is a
non-interface element.  If $P\sim\partial\Omega$, then
$v_h\in V_{h,0}$ vanishes on $P\cap\partial\Omega$.  The standard
Poincar\'e estimate on the boundary element therefore gives
\[
|m_P|^2
\le
C|v_h|_{1,P}^2.
\]
Since $|P\cap\partial\Omega|\le Ch_K$,
\begin{equation}
\label{eq:graph-boundary-control}
\sum_{P\sim\partial\Omega}
\frac{|P\cap\partial\Omega|}{h_K}m_P^2
\le
C|v_h|_B^2.
\end{equation}

Combining
\eqref{eq:graph-edge-control},
\eqref{eq:graph-interface-control}, and
\eqref{eq:graph-boundary-control}
proves \eqref{eq:local-graph-control}.
\end{proof}

It therefore remains to control the weighted $\ell^2$ norm of the
piecewise means by $\mathcal E_{\mathcal G}(m)$.

\subsection{Geometric path family}

For almost every $x\in\Omega$, we choose a piecewise linear path
\[
C_x=\bigcup_{j=1}^{J_x}b_j(x)
\]
joining $x$ to $\partial\Omega$, where each $b_j(x)$ is a straight
line segment.  The paths are chosen according to the fixed geometry
of $\Omega$ and the closed interface $\Gamma$ so that
\begin{equation}
J_x\le J_0,
\qquad
N_\Gamma(x)\le1,
\label{eq:path-crossing}
\end{equation}
where $N_\Gamma(x)$ denotes the number of intersections of $C_x$
with $\Gamma_h$, and $J_0$ is independent of $h$ and $x$.

The straight portions of the paths are chosen from a fixed finite
collection of directional families.  More precisely, each $b_j(x)$
is parallel to one of the unit vectors
\(
d_1,\ldots,d_M,
\)
where $M$ is independent of $h$.

To construct such paths, points in the exterior subdomain are joined
to $\partial\Omega$ without crossing $\Gamma$, whereas points in the
enclosed subdomain are first joined transversely to $\Gamma$, cross
the interface once, and then continue through the exterior subdomain
to $\partial\Omega$.  Since $\Gamma$ is fixed and smooth, it may be
covered by finitely many graph neighborhoods in which fixed transverse
directions can be chosen.  For sufficiently small $h$, the polygonal
interface $\Gamma_h$ lies in the corresponding tubular neighborhood
of $\Gamma$ and preserves this one-crossing property.  Hence
\(
N_\Gamma(x)\le1
\)
for almost every $x\in\Omega$.

We shall use the following regularity property of this fixed path
construction.  Up to sets of measure zero, $\Omega$ is covered by a
fixed finite collection of sets $\Omega_\ell$ on each of which the
paths admit coordinates
\[
x=\Phi_\ell(s,t),
\qquad
(s,t)\in D_\ell,
\]
where $s$ labels the paths and $t$ parametrizes position along them.
On each straight portion having direction $d$, the parameter $s$ is
a uniformly regular transverse coordinate: if $d^\perp$ is a unit
vector perpendicular to $d$, then
\[
c|s_1-s_2|
\le
|(\Phi_\ell(s_1,t_1)-\Phi_\ell(s_2,t_2))\cdot d^\perp|
\le
C|s_1-s_2|
\]
whenever the two points lie on the corresponding parallel path
segments.  The maps $\Phi_\ell$ are uniformly Lipschitz, their
Jacobians are uniformly bounded, and the ranges of $t$ have uniformly
bounded length.  All these bounds, as well as the number of sets
$\Omega_\ell$, depend only on the fixed geometry and are independent
of $h$ and of the position of $\Gamma_h$ relative to the background
mesh.

\begin{proposition}[Uniform path-length bound]
\label{prop:path-length}
For almost every $x\in\Omega$,
\[
\sum_{e:\,e\cap C_x\ne\varnothing}h_e\le C,
\]
where $C$ is independent of $h$ and of the position of the interface
relative to the background mesh.
\end{proposition}

\begin{proof}
For each straight portion $b_j(x)$ of $C_x$, the standard
line-crossing estimate for a conforming shape-regular triangulation gives
\[
\sum_{e:\,e\cap b_j(x)\ne\varnothing}h_e
\le C\bigl(|b_j(x)|+h\bigr)\le C.
\]
Here the constant depends only on the shape-regularity constant and the
fixed domain; no quasi-uniformity is required.  Since
$J_x\le J_0$ by \eqref{eq:path-crossing},
\[
\sum_{e:\,e\cap C_x\ne\varnothing}h_e
\le
\sum_{j=1}^{J_x}
\sum_{e:\,e\cap b_j(x)\ne\varnothing}h_e
\le CJ_0\le C.
\]
\end{proof}

\subsection{Congestion of the path family}

For a nonempty portion $a$ of a background mesh edge, define
\[
\chi_a(x)=
\begin{cases}
1, & C_x\cap a\ne\varnothing,\\
0, & C_x\cap a=\varnothing.
\end{cases}
\]
For $K\in\mathcal T_h^I$, similarly define
\[
\chi_{\Gamma_{h,K}}(x)=
\begin{cases}
1, & C_x\cap\Gamma_{h,K}\ne\varnothing,\\
0, & C_x\cap\Gamma_{h,K}=\varnothing.
\end{cases}
\]
Let
\[
\mathcal E_h^\partial
:=
\{e\in\mathcal E_h:e\subset\partial\Omega\}
\]
denote the set of boundary mesh edges.  For $e\in\mathcal E_h^\partial$,
let
\[
\chi_e^\partial(x)=
\begin{cases}
1, & C_x\text{ terminates through }e,\\
0, & \text{otherwise}.
\end{cases}
\]

\begin{proposition}[Uniform congestion]
\label{prop:uniform-congestion}
For every nonempty mesh-edge portion $a$,
\[
\int_\Omega\chi_a(x)\,dx\le C|a|,
\]
for every $K\in\mathcal T_h^I$,
\[
\int_\Omega\chi_{\Gamma_{h,K}}(x)\,dx
\le C|\Gamma_{h,K}|,
\]
and for every $e\in\mathcal E_h^\partial$,
\[
\int_\Omega\chi_e^\partial(x)\,dx\le C|e|.
\]
The constant is independent of $h$ and of the cut position.
\end{proposition}

\begin{proof}
It suffices to consider one of the finitely many regular
parametrizations and one straight portion of its paths.  Let $d$ be
the fixed unit direction of this portion and let $d^\perp$ be a unit
vector perpendicular to $d$.

Let $S$ be a line segment, and let $I_S$ denote the set of transverse
parameters $s$ for which the corresponding straight path portions
intersect $S$.  By the transverse regularity of the path family,
\[
|I_S|
\le
C|\operatorname{proj}_{d^\perp}S|
\le C|S|.
\]
Writing
\[
x=\Phi_\ell(s,t)
\]
and using the uniform bound on the Jacobian together with the
uniformly bounded range of $t$, Fubini's theorem gives
\[
\bigl|
\{x\in\Omega_\ell:
\text{the corresponding straight portion of }C_x
\text{ intersects }S\}
\bigr|
\le
C\int_{I_S}\int dt\,ds
\le C|S|.
\]
Since there are only finitely many regular parametrizations and each
path contains at most $J_0$ straight portions,
\[
\bigl|\{x\in\Omega:C_x\cap S\ne\varnothing\}\bigr|
\le C|S|.
\]
Taking $S=a$ gives the mesh-edge estimate, while taking
$S=\Gamma_{h,K}$ gives the interface estimate.  The same argument applied to a boundary edge
$e\in\mathcal E_h^\partial$ gives the boundary estimate.
\end{proof}

\subsection{Weighted graph Poincar\'e inequality}

\begin{proposition}[Weighted RC graph Poincar\'e inequality]
\label{prop:graph-poincare}
Let $m=\{m_P\}_{P\in\mathcal P_h}$ be a graph function with boundary
value $m_0=0$.  Then
\begin{equation}
\label{eq:graph-poincare}
\sum_{P\in\mathcal P_h}|P|\,m_P^2
\le
C\,\mathcal E_{\mathcal G}(m),
\end{equation}
where $C$ is independent of $h$ and of the cut position.
\end{proposition}

\begin{proof}
For almost every $x\in\Omega$, recording in order the polygonal pieces
traversed by $C_x$ produces a path in the graph from the polygonal
piece containing $x$ to the boundary vertex $0$.  We exclude the null
set of paths passing through mesh vertices, discrete-interface vertices,
or along mesh edges.  Here it is essential
that the graph contains the connections across all interior background
mesh edges, including the conforming edges between two non-interface
elements.

Let $P(x)$ denote the polygonal piece containing $x$.  Let
$\Pi_E^x$ denote the set of mesh-edge connections traversed by the
induced graph path.  Thus, for every $a\in\Pi_E^x$, $a$ is a
nonempty portion of an interior background mesh edge $e(a)$ shared
by two successive polygonal pieces.  Let $\Pi_\Gamma^x$ denote the
set of discrete interface connections traversed by the same path.

Let $P_b(x)$ be the last polygonal piece traversed before the path
reaches $\partial\Omega$, let
\[
b_x=P_b(x)\cap\partial\Omega,
\]
and let $K_x^\partial$ be the background element containing $P_b(x)$.
Since $\Gamma$ is a closed internal interface, for sufficiently small
$h$ the boundary elements are non-interface elements.
For $e\in\mathcal E_h^\partial$, let $K(e)$ be its unique adjacent
background element and let $P(e)=K(e)$.

Orienting the successive differences consistently with the graph
path, telescoping gives
\[
m_{P(x)}
=
\sum_{a\in\Pi_E^x}\Delta_a m
+
\sum_{\Gamma_{h,K}\in\Pi_\Gamma^x}
\Delta_{\Gamma,K}m
+
\Delta_\partial m,
\]
where
\[
|\Delta_a m|=|m_P-m_Q|,
\qquad
|\Delta_{\Gamma,K}m|
=
|m_{K_h^+}-m_{K_h^-}|,
\]
and
\[
|\Delta_\partial m|
=
|m_{P_b(x)}-m_0|
=
|m_{P_b(x)}|.
\]

For the weighted Cauchy--Schwarz inequality, associate the auxiliary
weight $h_{e(a)}$ with a mesh-edge connection $a$, the weight $1$
with a discrete interface connection, and the weight
$h_{K_x^\partial}$ with the final boundary connection.  Thus
\[
\begin{aligned}
|m_{P(x)}|^2
\le{}&
L(x)
\Bigg[
\sum_{a\in\Pi_E^x}
\frac{|\Delta_a m|^2}{h_{e(a)}}
+
\sum_{\Gamma_{h,K}\in\Pi_\Gamma^x}
|\Delta_{\Gamma,K}m|^2
+
\frac{|\Delta_\partial m|^2}{h_{K_x^\partial}}
\Bigg],
\end{aligned}
\]
where
\[
L(x)
=
\sum_{a\in\Pi_E^x}h_{e(a)}
+
\#\Pi_\Gamma^x
+
h_{K_x^\partial}.
\]
Since
\(
\#\Pi_\Gamma^x\le N_\Gamma(x),
\)
Proposition~\ref{prop:path-length} and
\eqref{eq:path-crossing} imply
\(
L(x)\le C.
\)
Therefore
\begin{equation}
\label{eq:path-cs}
|m_{P(x)}|^2
\le
C\left[
\sum_{a\in\Pi_E^x}
\frac{|\Delta_a m|^2}{h_{e(a)}}
+
\sum_{\Gamma_{h,K}\in\Pi_\Gamma^x}
|\Delta_{\Gamma,K}m|^2
+
\frac{|\Delta_\partial m|^2}{h_{K_x^\partial}}
\right].
\end{equation}

Integrating \eqref{eq:path-cs} over $\Omega$ and using
\[
\int_\Omega |m_{P(x)}|^2\,dx
=
\sum_{P\in\mathcal P_h}|P|m_P^2,
\]
we obtain, after interchanging the finite sums and the integral,
\begin{align*}
\sum_{P\in\mathcal P_h}|P|m_P^2
\le{}&
C
\sum_{e\in\mathcal E_h^\circ}
\sum_{a\in\mathcal A_e}
\frac{|\Delta_a m|^2}{h_e}
\int_\Omega\chi_a(x)\,dx
\\
&+
C\sum_{K\in\mathcal T_h^I}
|\Delta_{\Gamma,K}m|^2
\int_\Omega\chi_{\Gamma_{h,K}}(x)\,dx
\\
&+
C\sum_{e\in\mathcal E_h^\partial}
\frac{|m_{P(e)}|^2}{h_{K(e)}}
\int_\Omega\chi_e^\partial(x)\,dx .
\end{align*}
Using Proposition~\ref{prop:uniform-congestion}, and collecting the
boundary-edge contributions belonging to the same boundary element,
we therefore obtain
\[
\begin{aligned}
\sum_{P\in\mathcal P_h}|P|m_P^2
\le C\Bigg[
&
\sum_{e\in\mathcal E_h^\circ}
\sum_{a\in\mathcal A_e}
\frac{|a|}{h_e}(m_P-m_Q)^2
\\
&+
\sum_{K\in\mathcal T_h^I}
|\Gamma_{h,K}|
(m_{K_h^+}-m_{K_h^-})^2
\\
&+
\sum_{P\sim\partial\Omega}
\frac{|P\cap\partial\Omega|}{h_K}m_P^2
\Bigg].
\end{aligned}
\]
The expression in brackets is precisely
$\mathcal E_{\mathcal G}(m)$ defined in
\eqref{eq:graph-energy}.  This proves
\eqref{eq:graph-poincare}.
\end{proof}

\subsection{Discrete Poincar\'e inequality}

\begin{theorem}[Discrete Poincar\'e inequality]
\label{thm:discrete-poincare}
Let $V_{h,0}$ be the RC-IFE space satisfying the homogeneous
Dirichlet boundary condition.  Then
\begin{equation}
\label{eq:discrete-poincare}
\|v_h\|_{0,\Omega}^2
\le
C\left(
|v_h|_B^2+
|v_h|_E^2+
|v_h|_I^2
\right),
\qquad v_h\in V_{h,0},
\end{equation}
where $C$ is independent of $h$ and of the cut position.
Consequently,
\[
\|v_h\|_{0,\Omega}
\le C\|v_h\|_h .
\]
\end{theorem}

\begin{proof}
For each $P\in\mathcal P_h$, let
\[
m_P=\frac1{|P|}\int_Pv_h\,dx.
\]
Then
\[
v_h=(v_h-m_P)+m_P
\qquad\hbox{on }P,
\]
and hence
\[
\|v_h\|_{0,P}^2
\le
2\|v_h-m_P\|_{0,P}^2
+
2|P|m_P^2.
\]
Summing over $P\in\mathcal P_h$ gives
\begin{equation}
\label{eq:poincare-split}
\|v_h\|_{0,\Omega}^2
\le
2\sum_{P\in\mathcal P_h}\|v_h-m_P\|_{0,P}^2
+
2\sum_{P\in\mathcal P_h}|P|m_P^2.
\end{equation}

On ordinary elements the standard elementwise Poincar\'e inequality
applies, while on interface elements Assumption~2.1(4) gives the same
estimate uniformly on the two polygonal subregions.  Thus
\[
\|v_h-m_P\|_{0,P}^2
\le C h_P^2 |v_h|_{1,P}^2,
\]
where $C$ is independent of the cut position.
Therefore
\begin{equation}
\label{eq:local-fluctuation}
\sum_{P\in\mathcal P_h}\|v_h-m_P\|_{0,P}^2
\le C|v_h|_B^2 .
\end{equation}

For the cell means,
Proposition~\ref{prop:graph-poincare} and
\eqref{eq:local-graph-control} give
\begin{equation}
\label{eq:mean-control}
\sum_{P\in\mathcal P_h}|P|m_P^2
\le
C\left(
|v_h|_B^2+
|v_h|_E^2+
|v_h|_I^2
\right).
\end{equation}
Combining \eqref{eq:poincare-split},
\eqref{eq:local-fluctuation}, and
\eqref{eq:mean-control} proves
\eqref{eq:discrete-poincare}.

The final assertion follows from
\[
|v_h|_B^2+|v_h|_E^2+|v_h|_I^2
\le\|v_h\|_h^2.
\]
\end{proof}

\begin{corollary}[Control of interface means]
\label{cor:interface-cell-means}
Let
\[
m_{K_h^-}
=
\frac1{|K_h^-|}
\int_{K_h^-}v_h^-\,dx .
\]
Then
\[
\sum_{K\in\mathcal T_h^I}
h_K^2|m_{K_h^-}|^2
\le C\|v_h\|_h^2.
\]
If
\[
\bar v_K^-
=
\frac1{|\Gamma_{h,K}|}
\int_{\Gamma_{h,K}}v_h^-\,ds,
\]
then
\[
\sum_{K\in\mathcal T_h^I}
h_K^2|\bar v_K^-|^2
\le C\|v_h\|_h^2.
\]
\end{corollary}

\begin{proof}
Since
\(
|K_h^-|\simeq h_K^2,
\)
the first estimate follows from
Proposition~\ref{prop:graph-poincare} and
\eqref{eq:local-graph-control}.  The interface bridge estimate~\eqref{eq:mean-trace-interface} gives
\[
|\bar v_K^--m_{K_h^-}|^2
\le C|v_h^-|_{1,K_h^-}^2.
\]
Hence
\[
|\bar v_K^-|^2
\le
2|m_{K_h^-}|^2
+
C|v_h^-|_{1,K_h^-}^2.
\]
Multiplication by $h_K^2$, summation over the interface elements, and
the first estimate yield
\[
\sum_{K\in\mathcal T_h^I}
h_K^2|\bar v_K^-|^2
\le C\|v_h\|_h^2.
\]
\end{proof}

\end{document}